\pdfoutput=1
\documentclass[11pt]{article}
\usepackage[margin=1in]{geometry}
\usepackage[T1]{fontenc}
\usepackage{lmodern}
\usepackage{amsmath,amssymb,amsthm,mathtools}
\usepackage{booktabs,array,graphicx,microtype}
\usepackage[numbers,sort&compress]{natbib}
\usepackage[colorlinks=true,linkcolor=blue,citecolor=blue,urlcolor=blue]{hyperref}
\hypersetup{pdftitle={COHATO is not optimal for symmetric rendezvous search on the circle},pdfauthor={Donglei Du},pdfsubject={Symmetric rendezvous search on an unoriented circle},pdfkeywords={symmetric rendezvous, search games, circle, semidefinite programming, renewal strategies, computer-assisted proof}}
\newtheorem{theorem}{Theorem}[section]
\newtheorem{lemma}[theorem]{Lemma}
\newtheorem{proposition}[theorem]{Proposition}
\newtheorem{corollary}[theorem]{Corollary}
\theoremstyle{definition}

\theoremstyle{remark}

\DeclareMathOperator{\osc}{osc}
\DeclareMathOperator{\Var}{Var}
\DeclareMathOperator{\conv}{conv}
\DeclareMathOperator{\dist}{dist}
\newcommand{\E}{\mathbb E}
\newcommand{\Prb}{\mathbb P}
\DeclareMathOperator{\TV}{TV}
\allowdisplaybreaks[1]
\title{COHATO is not optimal for symmetric rendezvous search on the circle}
\author{Donglei Du\\[0.4em]
\small Faculty of Management, University of New Brunswick\\
\small Fredericton, NB E3B 5A3, Canada\\[0.2em]
\small \href{mailto:ddu@unb.ca}{ddu@unb.ca}\quad ORCID: 0000-0003-0111-8572}
\date{December 1, 2026}
\newcommand{\LowerDisplay}{0.657242331295}
\newcommand{\UpperDisplay}{0.723634517342}
\newcommand{\LowerDecimal}{0.6572423312951876662998191754006}
\newcommand{\UpperDecimal}{0.7236345173410845019147627177185}
\newcommand{\JointDecimal}{0.0091953198516228004437956717472}
\newcommand{\FirstRoundCost}{0.723539236772}
\newcommand{\FirstRoundFailure}{0.000131813764}
\newcommand{\MaxRowSum}{0.000133443879}

\begin{document}
\maketitle
\begin{abstract}
Two players start independently and uniformly on an unmarked circle of
circumference $L$, share no orientation, and independently use the same
randomized unit-speed strategy. We disprove Alpern's conjecture, documented
by Anderson and Weber in 1990, that the coin-half-tour (COHATO) strategy
is optimal. We prove that COHATO uniquely minimizes the expected meeting
time among strategies repeating a single deterministic trajectory in
independently chosen fair directions, but is not locally optimal among
all symmetric strategies. Strategies repeatedly sampling from a distribution of at most $N$ trajectories
of a common duration with fresh fair directions approximate the unrestricted optimum
with additive error $O(L\log N/N)$, and the infimum at each fixed $N$ is
attained when speed at most one is allowed. An explicit example shows that
optimality under arbitrary changes to the probabilities of finite sequences
of supported trajectories does not imply unrestricted optimality. These
results and an explicit eight-trajectory refutation require at most
elementary finite matrix calculations. Using an exact finite-state renewal
representation and continuous geometric inequalities combined through
semidefinite moment constraints, we establish the computer-assisted bounds
\[
 \LowerDisplay L<R_{\mathrm{sym}}(L)<\UpperDisplay L,
\]
where $R_{\mathrm{sym}}(L)$ denotes the infimum of expected meeting time.
Both bounds are verified by exact integer and rational arithmetic;
complete strategies, certificates, and verification programs accompany the
paper.
\end{abstract}
\section{Introduction}

Symmetric rendezvous asks how two players can minimize their expected
meeting time when they independently use the same randomized strategy.
On an unmarked circle, the players have neither a common destination
nor a common orientation. A natural strategy is coin-half-tour
(COHATO): independently choose either direction with probability $1/2$,
travel half the circumference, and repeat with fresh choices. On a circle
of circumference $L$, its expected meeting time is $3L/4$. Its optimality
was conjectured by Alpern, documented by Anderson and Weber in 1990
\cite[Section~4.1, p.~848]{andersonweber1990}, and restated by
Alpern~\cite[Problem~2]{alpern2013}. We disprove this longstanding
conjecture and develop geometric and variational methods for the optimum.

\subsection{Main results}

Let $R_{\rm sym}(L)$ be the infimum of expected meeting time for players
starting independently and uniformly on the circle, with no shared
orientation or point labels. They independently sample the same
unit-speed strategy, using only private randomness, elapsed time, and
absence of contact. Contact includes a crossing. Write $\tau$ for the
first meeting time and $S(t)=\Prb(\tau>t)$ for survival. A path of speed
at most one is admissible for the lower-bound analysis; unit speed
means speed one almost everywhere. There is no restriction on reversal
times or private memory. We normalize the circumference to one in the
proofs; Section~\ref{sec:model} gives the formal model.

Theorem~\ref{thm:single-trajectory} proves that COHATO uniquely
minimizes expected meeting time among strategies repeating one fixed
deterministic trajectory with independently chosen fair directions,
allowing arbitrary duration and reversals. Theorem~\ref{thm:curvature}
exhibits unit-speed strategy laws converging to COHATO in total-variation
distance with expected meeting times
$L(3/4-5\varepsilon^2/64)$, $0\le\varepsilon\le1/4$.
Here total-variation distance is the supremum of absolute differences of
probabilities of measurable events. Proposition~\ref{sup:eight-word}
gives a repeating distribution on eight trajectories with expected
meeting time $979L/1336<3L/4$. These are analytic results, involving at
most elementary finite matrix calculations.

\begin{theorem}[Bounds for symmetric circle rendezvous]\label{intro:main}
For every $L>0$,
\[
 C_*L\le R_{\rm sym}(L)\le UL,
\]
where the exact rational constants satisfy
\begin{equation}\label{intro:bounds}
 \begin{aligned} C_*&=\LowerDecimal\ldots,\\ U&=\UpperDecimal\ldots.\end{aligned}
\end{equation}
In particular, $\LowerDisplay L<R_{\rm sym}(L)<\UpperDisplay L$.
The lower bound holds for arbitrary continuous admissible paths of
speed at most one. The upper bound is attained by an explicit
unit-speed strategy on 8,615 trajectories. The two speed conventions
have the same infimum.
\end{theorem}

Theorems~\ref{thm:approximation}, \ref{sup:best-upper}, and
\ref{low:main} establish the approximation, upper, and lower statements.

\paragraph{Renewal strategies.}
A renewal strategy independently samples a trajectory and a fair direction
at each repetition; we call one execution a round. A geometric condition
ensures simultaneous restarts after unsuccessful rounds even with unequal
trajectory durations. For words, namely sequences of signs specifying
equal-duration movements, partitioning the continuous relative offset
into intervals gives an exact renewal equation. A derivative of its value
with respect to the distribution guides strategy construction.
Theorem~\ref{thm:renewal-approximation} establishes approximation by
common-duration renewals on at most $N$ trajectories with additive error
$O(L\log N/N)$, and attainment at fixed $N$ in the speed-at-most-one
class. Theorem~\ref{thm:history-obstruction} proves that a strictly suboptimal renewal can resist arbitrary changes to the probabilities
of finite sequences of trajectories in its support.

\paragraph{Lower bounds for arbitrary continuous paths.}
The relative-range formula, a sharp early-time inequality for the loss of
absolute displacement, and quantile variance identities provide geometric
constraints on the survival function. Moments of the positions at several
times and of the intervening velocities connect early and later survival,
accounting for repeated crossings. Encoding movements by moving semicircles
gives further constraints on the distribution of histories. The final lower
certificate combines these inequalities on one survival function, including
its infinite-horizon tail. The strongest two numerical bounds use
computer-assisted proofs with exact arithmetic.

\subsection{Relation to the literature}\label{sec:related-work}

Alpern~\cite{alpern1995} formulates rendezvous on compact metric spaces
using groups of isometries to represent shared spatial information.
The full circle isometry group describes the present model. The
survey~\cite{alpern2002survey}, monograph~\cite{alperngal2003}, and
Problem~2 of~\cite{alpern2013} distinguish it from nearby models. In
particular, Howard~\cite{howard1999} determines the value when players may use different strategies:
$L/2$ without common orientation and $L/4$ with common orientation
(with speed at most one); Alpern~\cite{alpern2000} extends the
asymmetric analysis to nonuniform distance laws. With common point
labels the symmetric circle instead has an optimal strategy in which both players move toward a predetermined
point, giving expected meeting time $L/3$~\cite{alpern2002networks}. These results use
coordination resources absent here. COHATO is optimal in the zero-sum
mobile-hider search game on the circle~\cite[Theorem~4.10]{alperngal2003}.
Our restricted optimality theorem instead concerns a cooperative
symmetric renewal class; its unrestricted nonoptimality does not
contradict the search-game result. The general existence argument for
relaxed path laws and the Nash necessary condition are classical
(\cite[Section~2]{alpern2002survey}); the bounded-support attainment,
rate, and all-history counterexample address the additional renewal
restriction.

The closest methodological predecessors on a continuous space are
studies of the unoriented line. Uthaisombut~\cite{uthaisombut2006}
uses move patterns of unequal lengths and selection probabilities
that depend on previous patterns. Han, Du, Vera, and Zuluaga~\cite{hanetal2008}
prove a grid-strategy reduction for known initial separation and use
absorbing chains, fractional quadratic programming, and semidefinite
relaxations. Alpern~\cite{alpern2007} develops information-based lower
bounds by revealing past actions and chance moves. Unequal-length
patterns and these optimization tools are thus established techniques.
Here the condition ensuring simultaneous restarts and preservation of the
fractional coordinate of the relative offset within each interval give an exact finite-state representation of a
\emph{continuous} initial separation. On the lower side our inequalities for endpoint distributions and
velocity moments at several times apply directly to all continuous paths,
without assuming that restricting reversal times to a grid preserves the
optimal value.

In discrete-location rendezvous, Anderson and Weber~\cite{andersonweber1990}
introduce a canonical waiting-and-touring strategy, and
Weber~\cite{weber2012} proves its optimality on three locations by
positive-semidefinite bounds. Cembrano, Fischer, and
Klimm~\cite{cembranoetal2026} improve the Anderson--Weber strategy on
every finite complete graph with at least four vertices by correlating
successive tours. Their result and the present COHATO refutation share
the principle that richer private temporal structure can outperform
natural repeated patterns. The models differ in travel geometry and
meeting events: discrete location selection does not give the
continuous relative-range formula for the probability of meeting studied here. Our moving-semicircle encoding uses finite histories to obtain lower bounds on arbitrary continuous paths, rather than to restrict their motion to discrete locations. In particular,
neither counterexample is a direct consequence of the other.

Alpern~\cite{alpern2013} introduces the circle as a one-dimensional
analogue of the astronaut problem on a featureless sphere. Henrichsen,
Parente, Wierman, and Zhao~\cite{henrichsenetal2025} obtain upper bounds
for the sphere with positive detection radius. The circle has exact
contact and a relative path with interval image; this is the geometric
mechanism behind its survival kernel. The present results resolve the
COHATO optimality conjecture as formulated in~\cite{alpern2013}, while
the exact symmetric value is still open.

\paragraph{Organization.}
Sections~\ref{sec:model} and~\ref{sec:cohato} give the model and the
analytic results on COHATO. Section~\ref{sup:section} develops renewal
strategies, their approximation and attainment, and their optimality
conditions. Sections~\ref{sec:early-energy}--\ref{sec:history-encoding}
establish the lower bound. Section~\ref{sec:verification} describes the
verification package and the remaining attainment conjecture.

\section{The continuous model and variational formulation}\label{sec:model}

\subsection{Paths, information, and normalization}

Identify the unit circle with $\mathbb R/\mathbb Z$. A nominal path is
a real function $f:[0,\infty)\to\mathbb R$ with $f(0)=0$ and
$|f(t)-f(s)|\le |t-s|$. Equivalently, it is absolutely continuous on
compact intervals and $|f'|\le1$ almost everywhere. A unit-speed path
additionally satisfies $|f'|=1$ almost everywhere. Its value records signed displacement from the player's initial position,
measured in the player's local orientation. A mixed strategy
is a Borel probability law on the admissible path space (or on its
unit-speed subclass when required), using the topology of uniform
convergence on compact time intervals. The two players draw independent
paths $f,g$ from the same law. Their physical positions are
\[
 X_0+\varepsilon f(t)\pmod1,
 \qquad Y_0+\eta g(t)\pmod1,
\]
where $X_0,Y_0$ are independent uniform positions and
$\varepsilon,\eta$ are independent signs taking $+1$ and $-1$ with
probability $1/2$ each. All these random
objects are independent. This is the rotation- and reflection-invariant
placement model. It gives the players no common point label or
orientation. The relative offset is $Y_0+\eta g(t)-X_0-\varepsilon f(t)$
modulo one; the initial offset is uniform and independent of the paths.

The players have a common starting time and know elapsed time. They
detect exact contact, including a crossing, and can reverse
instantaneously. Before contact the only external observation is that
contact has not occurred. A strategy using private random choices and
private history can therefore be represented by sampling its entire
random instruction sequence in advance and following the path it
prescribes along the no-contact history. For $H>0$ the prefix is
$f|_{[0,H]}$, its induced distribution is a prefix law, and its continuation
is the displacement path $s\mapsto f(H+s)-f(H)$. A word with step duration $\Delta>0$ is a nonempty finite sequence of signs,
each prescribing velocity $+1$ or $-1$ for one interval of length $\Delta$.
A word can specify a prefix but not a complete infinite path.

Let $\tau$ be the first meeting time and let $S(t)=\Pr(\tau>t)$.
For lower bounds we allow the larger path class $|f'|\le1$; every
upper construction uses $|f'|=1$ almost everywhere. Rescaling space and
time by $L$ gives
\[
 R_{\mathrm{sym}}(L)=L R_{\mathrm{sym}}(1).
\]
We use circumference one in the proofs, restoring $L$ by scaling.

\subsection{Relative range and survival}

For a continuous real path $r$ on $[0,t]$, define its range by
\[
 \osc_{[0,t]}r=\max_{0\le s\le t}r(s)-\min_{0\le s\le t}r(s).
\]
Its path variation (the supremum of sums of absolute successive increments
over finite partitions) is denoted by $\TV_{[0,t]}r$. This is distinct from
total-variation distance between probability laws. The notation $x_+=\max(x,0)$ is used throughout.

For fixed $f,g$, the survival kernel $S_t(f,g)$ is the conditional
probability of no meeting by time $t$, with the initial offset and
orientation signs still random. Its explicit expression is
\[
 S_t(f,g)=1-\frac12\sum_{\sigma\in\{-1,1\}}
 \min\{1,\osc_{[0,t]}(f+\sigma g)\}.
\]
The following lemma establishes this representation and its average.

\begin{lemma}[Survival kernel]\label{mod:kernel}
For independent nominal paths $f,g$ from a common law of speed at most
one,
\begin{equation}\label{mod:survival-kernel}
 S(t)=\mathbb E S_t(f,g)=1-\frac12\mathbb E\left[
 \min\{1,\osc_{[0,t]}(f-g)\}
 +\min\{1,\osc_{[0,t]}(f+g)\}\right].
\end{equation}
Furthermore, $S$ is nonincreasing and $1$-Lipschitz, and
$\mathbb E\tau=\int_0^\infty S(t)\,dt$.
\end{lemma}
\begin{proof}
For a fixed relative displacement path starting at zero, the initial
offsets that lead to meeting by time $t$ form its image or its reflected
image modulo one, depending on the sign convention for the offset. Continuity makes
its real image an interval, whose projected length is its range capped
at one. The four physical heading pairs give relative paths
$f-g,-(f-g),f+g,-(f+g)$ with equal probabilities. Reflection preserves
range, proving \eqref{mod:survival-kernel}.

The newly covered offset measure between two times is bounded by the
relative variation on that interval. For velocities $a,b\in[-1,1]$,
\[
 \frac{|a-b|+|a+b|}{2}=\max\{|a|,|b|\}\le1.
\]
Integrating proves the Lipschitz bound. Monotonicity follows from
inclusion of the visited sets, and the integral identity follows from
Tonelli's theorem.
\end{proof}

\subsection{Quadratic formulation of the expected meeting time}

Let $\mathcal F$ be the space of all real $1$-Lipschitz paths starting at
zero, with local uniform convergence. Write $K_H(f,g)$ for the integral
of the conditional survival probability $S_t(f,g)$ through time $H$.
This is the expected value of $\min\{\tau,H\}$ for the fixed paths
$f,g$, averaging only over the initial offset and orientation signs. Explicitly,
\[
 K_H(f,g)=\int_0^H\left[1-\frac12\sum_{\sigma\in\{-1,1\}}
       \min\{1,\osc_{[0,t]}(f+\sigma g)\}\right]dt.
\]
The infimum of the truncated expected meeting time over common independent
laws on admissible paths is
\begin{equation}\label{eq:truncated-variational}
 V_H=\inf_{\mu\in\mathcal P(\mathcal F)}
       \iint K_H(f,g)\,d\mu(f)\,d\mu(g).
\end{equation}
Here $\mathcal P(\mathcal F)$ is the set of Borel probability laws.
Let $K_\infty=\lim_{H\to\infty}K_H$. The expected meeting time when
the players independently use possibly different laws $\mu,\nu$ is
$J(\mu,\nu)=\iint K_\infty(f,g)\,d\mu(f)d\nu(g)$, allowing $+\infty$.
In the symmetric problem write $J(\mu)=J(\mu,\mu)$.
For the unit-speed problem the infimum is over laws supported on the
unit-speed subclass. The product $\mu\otimes\mu$ expresses both the
common-strategy condition and independence; exchangeability alone would
allow additional correlation and is not the model. The upper bound
constructs admissible product laws, while the lower bound certifies
necessary geometric and moment inequalities for every such law.
Theorem~\ref{thm:approximation} gives an explicit bridge from finite
quadratic programs to this path-space problem.

\section{Why COHATO is not optimal}
\label{sec:cohato}

The classical COHATO search-game calculation (Alpern and Gal~\cite[Theorem~4.10]{alperngal2003}) gives a constant expected meeting time
against any fixed opposing path. We recall the survival calculation
and the continuation value needed below.

\begin{theorem}[Expected meeting time against COHATO]\label{thm:equalizer}
Against an arbitrary fixed physical path of speed at most one, a player
using COHATO has survival probability, averaged over the uniform initial
offset and COHATO's independent direction choices,
\[
 S(k/2+s)=2^{-k}(1-s),\qquad k\in\mathbb Z_{\ge0},\quad 0\le s\le1/2.
\]
In particular, $J(\mu_0,\nu)=3/4$ for the COHATO law $\mu_0$ and every
admissible path law $\nu$.
When both players start fresh COHATO, their expected remaining time is
$3/4$ from every fixed nonzero relative offset.
\end{theorem}
\begin{proof}
During a half-tour, write $x(s)$ for the fixed opponent's displacement
from its position at the beginning of that tour. The two relative paths
$x(s)-s$ and $x(s)+s$ are respectively nonincreasing and nondecreasing.
Their ranges at elapsed time $s$ are $s-x(s)$ and $s+x(s)$, each at most
one. Their mean covered offset length is $s$. At the half-tour endpoint
let $a=1/2-x(1/2)$ and $b=1/2+x(1/2)$; then $a+b=1$.
With the convention that the terminal offset is the initial offset plus
the relative displacement, the survivors for the first direction
translate from $(a,1)$ to $(0,1-a)$; for the second they translate from
$(0,1-b)$ to $(b,1)$. These are complementary arcs, up to endpoints.
Averaging the two directions gives probability $1/2$ of no meeting
during the half-tour and a uniform terminal offset conditional on no
meeting. The next COHATO
coin is independent of all previous coins, so induction gives the stated
survival function. Integrating its half-tour pieces gives
$\sum_{k\ge0}2^{-k}(1/2-1/8)=3/4$.

For the last assertion, fix the initial offset $x\in(0,1)$.
Opposite-direction choices have probabilities $1/4$ each and give
meeting times $x/2$ and $(1-x)/2$. Equal-direction choices have total
probability $1/2$; they use time $1/2$ without meeting and preserve the offset. The number
of failed half-tours has a geometric tail. The mean $E(x)$ therefore
satisfies $E(x)=3/8+E(x)/2$, giving $E(x)=3/4$.
\end{proof}

\begin{theorem}[Optimality among strategies repeating one trajectory]
\label{thm:single-trajectory}
Consider a strategy in which each player repeatedly executes
a fixed deterministic trajectory $f:[0,H]\to\mathbb R$,
with $f(0)=0$ and speed at most one, choosing an independent
fair direction at the beginning of every repetition.
Among all such strategies and all $H>0$, COHATO uniquely
minimizes the expected meeting time, up to reflection.

On the unit circle, the minimum is $3/4$, attained by
$H=1/2$ and $f(t)=t$.
\end{theorem}

\begin{proof}
Put $\ell=2H$. Reflect $f$, if necessary, so that its
terminal displacement is nonnegative, and write
$d=2f(H)$.

Let the minimum and maximum of $2f$ over one repetition
be $-A$ and $d+B$, respectively, where $A,B\ge0$.
The speed constraint gives
\[
 d+2(A+B)\le \ell.
\]

Couple the given strategy with the strategy that replaces
$f$ by straight unit-speed motion of the same duration,
using the same independent direction choices.

The relative direction in each repetition is represented
by a random variable taking values $-1,0,1$ with
probabilities $1/4,1/2,1/4$, respectively. Let $W_n$
be the range of the resulting integer-valued random walk
through its first $n$ steps, including its initial position.

At the end of repetition $n$, the relative range of the
original strategy is at most
\[
 dW_n+2\max\{A,B\}
 \le dW_n+\ell-d.
\]
Whenever $W_n\ge1$, this is at most $\ell W_n$,
the relative range of the straight-motion strategy.
If $W_n=0$, both relative ranges are zero.

The domination also holds between repetition endpoints.
During a repetition in which the straight-motion range
does not increase, use the comparison at its endpoint
and monotonicity of the original range. During a
repetition in which the straight-motion range increases,
it increases at speed two throughout that repetition. The original range
is nondecreasing and $2$-Lipschitz, so domination at the beginning of
that repetition implies domination throughout it.

Thus the straight-motion strategy has at least as large
a relative range at every time under this coupling.
The survival formula~\eqref{mod:survival-kernel} implies
that its expected meeting time is no greater.

It remains to optimize the duration of straight motion.
When the integer-valued random walk first attains range
$k$, it is at an endpoint of its visited interval.
The expected number of steps until its range increases
to $k+1$ is $2(k+1)$.

Indeed, after translating the visited interval to
$\{0,\ldots,k\}$, the expected exit time from position
$i$ is
\[
 2(i+1)(k+1-i),
\]
as follows from the elementary difference equation for
the lazy symmetric random walk with absorbing boundaries
at $-1$ and $k+1$.

Before the last step of this waiting period, the relative
range remains $k\ell$. During the last step, it increases
at speed two from $k\ell$ to $(k+1)\ell$.

All range-expanding movements contribute exactly
$\frac12\int_0^1(1-r)\,dr=1/4$ to the mean. The other rounds at range
$k\ell$ have expected number $2k+1$, and each contributes
$(\ell/2)(1-k\ell)_+$. Hence
\[
 J_{\rm straight}(\ell)
 =
 \frac14+
 \frac{\ell}{2}
 \sum_{k\ge0}(2k+1)(1-k\ell)_+.
\]

For $\ell\ge1$, this becomes
\[
 J_{\rm straight}(\ell)=\frac14+\frac{\ell}{2}.
\]
For every positive integer $m$,
\[
 J_{\rm straight}(1/m)
 =
 \frac m6+\frac12+\frac1{12m}.
\]
Between consecutive reciprocal integers, the objective
is concave in $\ell$, so its minimum on each such
interval occurs at an endpoint.

These formulas show that the unique minimizing step
length is $\ell=1$, corresponding to $H=1/2$,
with expected meeting time $3/4$.

Finally, at this duration, any trajectory other than
straight unit-speed motion, up to reflection, has
\[
 \osc_{[0,1/2]}(2f)<1.
\]
The relative-range comparison is then strict over a
time interval of positive length when the players
choose opposite directions in their first repetition.
Consequently, its expected meeting time is strictly
larger than $3/4$.
\end{proof}

Let $\mu_0$ denote the complete COHATO law in the representation with a positive first half-tour: the first half-tour uses velocity $+1$, subsequent half-tour signs are independent and fair, and the independent physical sign supplies the first fair heading. This representation gives exactly the usual physical COHATO law. By Theorem~\ref{thm:equalizer},
if $J(\nu)<\infty$, then for $0\le\varepsilon\le1$ the mixture used by both players has expected meeting time
\begin{equation}\label{eq:equalizer-mixture}
 J((1-\varepsilon)\mu_0+\varepsilon\nu)
 =\frac34+\varepsilon^2\bigl(J(\nu)-\tfrac34\bigr).
\end{equation}
The mixed term $J(\mu_0,\nu)$ is constant even when $\nu$ does not use
repeated words. Thus every such mixture with $J(\nu)<\infty$ has zero
first derivative at $\varepsilon=0$.
The following construction exhibits a feasible signed change of prefix probabilities, meaning a zero-sum
change that keeps all probabilities nonnegative for small positive steps,
with strictly negative second derivative of the expected meeting time.

\begin{theorem}[Negative second variation at COHATO]\label{thm:curvature}
There is a family of common independent unit-speed laws $\mu_\varepsilon$,
$0\le\varepsilon\le1/4$, with $\mu_0$ equal to COHATO, for which
\[
 J(\mu_\varepsilon)=\frac34-\frac5{64}\varepsilon^2,
 \qquad \|\mu_\varepsilon-\mu_0\|_{\rm TV}\le\varepsilon.
\]
Here total-variation distance is the supremum of absolute differences
of probabilities of measurable events. In particular,
COHATO is not a local minimizer in this topology.
\end{theorem}
\begin{proof}
In each of the following six words, each letter specifies velocity
$+1$ or $-1$ for time $1/4$. Each player independently chooses a word
and a fair physical orientation sign. After its six letters, the player
starts fresh COHATO if no meeting has occurred.
\begin{center}
\begin{tabular}{lcc}
\toprule
Prefix & COHATO mass & Perturbed mass\\
\midrule
\texttt{++----}&$1/4$&$1/4$\\
\texttt{++++--}&$1/4$&$1/4$\\
\texttt{++++++}&$1/4$&$1/4$\\
\texttt{++--++}&$1/4$&$1/4-\varepsilon$\\
\texttt{+--++-}&$0$&$\varepsilon/2$\\
\texttt{+--+-+}&$0$&$\varepsilon/2$\\
\bottomrule
\end{tabular}
\end{center}
For the six prefixes in table order, let $A_{ij}$ be the expected
meeting time truncated at $3/2$ and $B_{ij}$ the probability of no
meeting by $3/2$ for prefixes $i,j$, averaging over the uniform initial
offset and fair orientation signs. By the
last assertion of Theorem~\ref{thm:equalizer}, the matrix of expected meeting times with fresh COHATO continuation
is $K=A+(3/4)B$. Formula~\eqref{mod:survival-kernel}, integrated on each
quarter-step, gives
\[
 32K=\begin{pmatrix}
 40&16&16&24&24&24\\
 16&40&24&16&16&16\\
 16&24&40&16&16&16\\
 24&16&16&40&40&40\\
 24&16&16&40&42&33\\
 24&16&16&40&33&42
 \end{pmatrix}.
\]
For clarity, this computation only needs the sampled relative positions
at the seven quarter-time boundaries. Their increments are zero or
$\pm1/2$; the capped relative ranges are affine between consecutive
boundaries. Thus their integrals are exactly the trapezoid sums.
The ancillary verifier \texttt{verify\_cohato\_curvature.py} also checks
this matrix by direct integration of first meeting times on the two semicircles of possible initial offsets.

Put $p_0=(1/4,1/4,1/4,1/4,0,0)^{\mathsf T}$ and
$d=(0,0,0,-1,1/2,1/2)^{\mathsf T}$.
Direct multiplication gives
\[
 p_0^{\mathsf T}Kp_0=3/4,\quad p_0^{\mathsf T}Kd=0,\quad
 d^{\mathsf T}Kd=-5/64.
\]
All entries of $p_0+\varepsilon d$ are nonnegative in the stated range
and sum to one. Independent prefix choices give the quadratic objective
$(p_0+\varepsilon d)^{\mathsf T}K(p_0+\varepsilon d)$, establishing the
formula. The two prefix distributions can be coupled to agree with
probability at least $1-\varepsilon$, with the same orientation sign and continuation
choices on agreement. The stated total-variation bound follows.
\end{proof}

The decrease comes from pairs in which both players choose one of the
two new prefixes. This requires randomizing over different trajectories.

\section{Finite-state renewal and explicit strategies}
\label{sup:section}

The upper construction uses a finite collection of motion instructions
that the players repeat with fresh private randomness. Its analysis
retains the relative-offset distribution at the repetition times.
The resulting state space is finite even though the initial offset is
continuous.

\subsection{Words, synchronization, and compatibility}
\label{sup:words}

Fix an integer $m\ge1$ and put $\Delta=1/(2m)$. A \emph{word}
$w=(w_0,\ldots,w_{\ell(w)-1})$ is a nonempty finite sequence with
letters in $\{-1,+1\}$. Its duration is $h_w=\Delta\ell(w)$ and
its nominal path $f_w$ starts at zero and has velocity $w_k$ on
$[k\Delta,(k+1)\Delta]$. Choose a finite set of words
$\mathcal W$ and positive probabilities $(p_w)_{w\in\mathcal W}$
summing to one.

At the beginning of a \emph{round}, each player independently chooses
a word with law $p$ and a fair local direction. The player executes the
word in that direction and, if still unmatched at its endpoint, starts
another round with independent choices. A physical representation of
the fair local direction is a sign $\alpha\in\{-1,+1\}$; thus the
displacement in the round is $\alpha f_w$. Every movement has speed
one almost everywhere. Both players use the same rule, with independent
randomness. We may take the first letter of every word to be positive
by absorbing its sign into the fair direction choice.

All word choices and direction choices can be sampled privately at time
zero. Their concatenation defines a complete unit-speed path, so this
protocol is a common independently sampled mixed strategy on the
original path space. The finite word table specifies its entire
infinite-horizon law.

For words $w,z$ of unequal durations, the following condition ensures
that any pair using these words meets by the earlier ending time:
\begin{equation}\label{sup:sync}
 \operatorname{osc}_{[0,h_{wz}]}(f_w-f_z)\ge1,
 \qquad
 \operatorname{osc}_{[0,h_{wz}]}(f_w+f_z)\ge1,
 \qquad
 h_{wz}=\min\{h_w,h_z\},
 \quad h_w\ne h_z.
\end{equation}
Two words are called \emph{compatible} if they have equal duration or
satisfy \eqref{sup:sync}. A compatible support consists entirely of
pairwise compatible words; a compatible word distribution is a law on such a
support.

\begin{lemma}[Synchronization criterion]\label{sup:synchronization}
For two words of unequal durations, condition~\eqref{sup:sync} is
equivalent to meeting by the shorter duration for almost every initial
offset under every physical-heading pair. When it holds, meeting
occurs by that duration for every initial offset. Consequently,
under~\eqref{sup:sync}, every failed round has equal selected durations
and the players restart simultaneously.
\end{lemma}

\begin{proof}
For fixed headings the relative displacement is one of
$f_w-f_z$, $-(f_w-f_z)$, $f_w+f_z$, and $-(f_w+f_z)$.
The set of offsets met by time $h_{wz}$ is its continuous image modulo
one. A continuous real path has interval image, whose projection
covers the circle exactly when its range is at least one. A smaller
range leaves an open arc of positive length unvisited. Reflection
preserves range, proving the equivalence and the assertion for every
offset. Starting at the common initial time, induction over failed
rounds now gives simultaneous restarts: unequal selected durations
would have forced an earlier meeting.
\end{proof}

Condition~\eqref{sup:sync} depends only on the common part of the two
words up to the shorter duration. It therefore gives a direct test of whether a proposed finite set of
words can be used with simultaneous restarts after every unsuccessful round. The players implement synchronization through
their own word endpoints and the observed absence of a meeting.

Compatibility also gives a sharp necessary duration bound. If unequal
words are compatible and $h$ is the shorter duration, then
\[
 2\le\TV_{[0,h]}(f_w-f_z)
       +\TV_{[0,h]}(f_w+f_z)=2h.
\]
The equality uses $|a-b|+|a+b|=2$ for $a,b\in\{-1,1\}$, so
$h\ge1$. Equality is attainable: take $f(t)=t$ on $[0,1]$, let
$g(t)=t$ on $[0,1/2]$ and $g(t)=1-t$ on $[1/2,1]$, and extend
$g$ for one more step. The relative ranges of $f-g$ and $f+g$ both
equal one at time one. These are grid words for every $m\ge1$.

\subsection{An exact finite-state representation}
\label{sup:representation}

Partition the offsets into the $m$ open cells
\[
 I_i=\left(\frac{i}{m},\frac{i+1}{m}\right),
 \qquad i=0,\ldots,m-1,
\]
and write an offset in cell $i$ as $(i+r)/m$, where $0<r<1$.
At step boundaries, every relative displacement is an integer multiple
of $1/m$: its increment during a step belongs to
$\{-1/m,0,1/m\}$.

\begin{figure}[t]
\centering
\includegraphics[width=\textwidth]{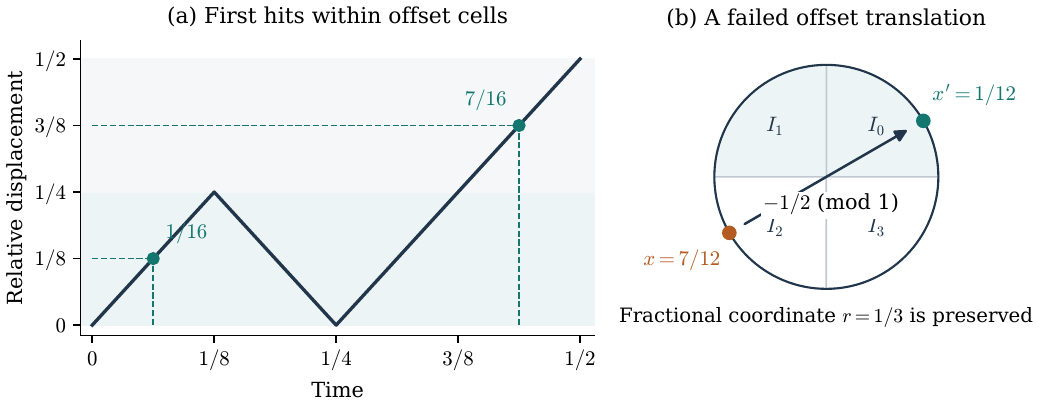}
\caption{Exact offset aggregation for $m=4$ and a fixed word--heading
pair. The relative path in (a) first visits the midpoint offsets
$1/8$ and $3/8$ at times $1/16$ and $7/16$. Throughout each traversed
open offset cell, the first meeting time is affine. The relative path's terminal displacement
is $1/2$, and offsets in the two lower cells of (b) have survived.
The example $x=7/12$ is translated to $x'=1/12$ after failure,
preserving $r=1/3$ in $x=(i+r)/4$. These cell coordinates are used
for analysis and require no shared physical orientation.}
\label{sup:geometry-figure}
\end{figure}

For a fixed pair of words and headings, a nonconstant relative segment
traverses exactly one offset cell. Within each traversed open cell,
the first segment hitting an offset is constant, and the hitting time
is affine in $r$. If the round ends without meeting, the time spent is the common word
duration and its terminal displacement is an integer multiple of
$1/m$. A failure consequently changes the cell index while preserving
the fractional coordinate $r$; Figure~\ref{sup:geometry-figure}
illustrates both mechanisms.

For a fixed ordered pair $(w,z)$, let $a_i(w,z;r)$ be the expected time
spent in its round from offset $(i+r)/m$, averaging the four heading
pairs. The time spent is the elapsed time until meeting if it occurs in the
round and the common duration otherwise. Define $Q_{ij}(w,z)$ as the probability
of failure and transition to cell $j$ from cell $i$, under the same
heading average. The transition probabilities are independent of $r$, and exchanging the words
preserves the four equally likely relative motions. For a word distribution $p$,
\[
 a_i(p;r)=\sum_{w,z}p_wp_z a_i(w,z;r),\qquad
 Q_{ij}(p)=\sum_{w,z}p_wp_z Q_{ij}(w,z).
\]
The quadratic dependence on the same $p$ for both players is essential.
For a fixed law suppress the argument $p$, writing $Q_{ij}$ and $a_i(r)$
for these averaged data. Each $a_i(r)$ is affine, and $Q$ is independent
of $r$. Write
\[
 a_i=a_i(1/2),\qquad
 a=(a_0,\ldots,a_{m-1})^{\mathsf T}.
\]
Thus $a_i$ is also the expected time spent in the round given a uniform
initial offset within cell $i$. The matrix $Q$ is
substochastic: it is nonnegative and every row sum is at most one.
Write $\rho(Q)$ for its spectral radius.

\begin{theorem}[Finite-state renewal]\label{sup:renewal}
Let a finite word distribution satisfy~\eqref{sup:sync}. For a uniform initial
offset, its mean meeting time is finite if and only if $\rho(Q)<1$.
When this condition holds,
\begin{equation}\label{sup:resolvent}
 \mathbb E\tau=\frac1m\mathbf1^{\mathsf T}(I-Q)^{-1}a.
\end{equation}
In particular, $\max_i\sum_jQ_{ij}<1$ is a sufficient condition for
finite expectation. If the word probabilities are rational, the value
in~\eqref{sup:resolvent} is rational.
\end{theorem}

\begin{proof}
Fix a fractional coordinate $r\in(0,1)$. On a failed round, the
players restart together with fresh independent choices, and $r$
is preserved. If $V_i(r)$ denotes the expected remaining time,
successive-round contributions give
\[
 V(r)=\sum_{k=0}^{\infty}Q^ka(r).
\]
For $\rho(Q)<1$, this series is finite and equals
$(I-Q)^{-1}a(r)$. It is affine in $r$. Integrating over the uniform
initial offset gives
\[
 \mathbb E\tau
 =\frac1m\sum_{i=0}^{m-1}\int_0^1V_i(r)\,dr
 =\frac1m\mathbf1^{\mathsf T}V(1/2),
\]
which proves~\eqref{sup:resolvent}. The cell boundaries have initial
probability zero and are invariant under the possible failed-round
translations, so they contribute zero to this integral.

For necessity, substochasticity gives $\rho(Q)\le1$. If
$\rho(Q)=1$, choose a nonzero nonnegative vector $x$ with $Qx=x$.
Let $M=\max_i x_i>0$ and let $A$ be the nonempty set of indices where
$x_i=M$. For $i\in A$,
\[
 M=\sum_jQ_{ij}x_j\le M\sum_jQ_{ij}\le M.
\]
Equality implies that the row sum is one and $Q_{ij}=0$ for
$j\notin A$. Thus a round starting in $A$ always fails and stays in
$A$. Uniform initial offset assigns $A$ positive probability.
Every failed round lasts at least $\Delta>0$, so the meeting time is
infinite on that event.

At a cell midpoint, a first meeting occurs halfway through a moving
relative segment. Its time is an odd multiple of $1/(4m)$, while a
failed round lasts an integer multiple of $1/(2m)$. Thus rational
word probabilities give rational entries of $a$ and $Q$, and hence a
rational value in~\eqref{sup:resolvent}.
\end{proof}

This representation retains a nonuniform distribution over cells after
failure. The cell index is an analytic state; the protocol uses only
the players' private word choices, elapsed time, and meeting detection.

\subsection{Reflection and uniform regeneration}
\label{sup:reflection}

Simultaneously reversing both physical headings reflects the initial
and terminal offsets. At the midpoints this gives
\begin{equation}\label{sup:reflection-identities}
 a_i=a_{m-1-i},\qquad
 Q_{ij}=Q_{m-1-i,m-1-j}.
\end{equation}
Let $\mathcal O$ be the partition of the cell indices into reflection
orbits (sets of the form $\{i,m-1-i\}$). It has
$\lceil m/2\rceil$ elements. For an orbit $A\in\mathcal O$, choose
any $i\in A$ and define
\[
 \bar a_A=a_i,\qquad
 \bar Q_{AB}=\sum_{j\in B}Q_{ij},\qquad
 \pi_A=\frac{|A|}{m}.
\]
The identities~\eqref{sup:reflection-identities} make these definitions
independent of the representative. The value vector is constant on
each orbit, and~\eqref{sup:resolvent} becomes
\begin{equation}\label{sup:orbit-resolvent}
 \mathbb E\tau=\pi^{\mathsf T}(I-\bar Q)^{-1}\bar a.
\end{equation}
For odd $m$, the central orbit has one element and all other orbits
have two. Reflection is applied to midpoint values, where it fixes
the fractional coordinate.

\begin{corollary}[Quarter-step regeneration]\label{sup:quarter-regeneration}
For $m=2$, every finite word distribution satisfying~\eqref{sup:sync} regenerates
the uniform offset distribution after a failed round. If $a_*$ and
$q_*$ are its expected time spent in a round and its probability of failure, respectively,
then, for $q_*<1$,
\begin{equation}\label{sup:scalar-renewal}
 \mathbb E\tau=\frac{a_*}{1-q_*}.
\end{equation}
\end{corollary}

\begin{proof}
Here reflection has one orbit. The matrix has the form
$Q=\left(\begin{smallmatrix}c&d\\d&c\end{smallmatrix}\right)$, and
the two midpoint expected times agree. Starting with equal cell masses,
the failed-round mass in each cell is $(c+d)/2$. The fractional
coordinate remains uniform: the transition event and terminal cell
do not depend on it, and it is preserved by every failed translation.
This proves uniform regeneration. Equation~\eqref{sup:scalar-renewal}
then follows from~\eqref{sup:orbit-resolvent}.
\end{proof}

COHATO is recovered by taking $m=1$ and the single one-letter word
$+$. Its expected time spent in a round is $3/8$ and its failure probability is $1/2$,
giving mean $3/4$. Quarter-step words permit additional relative
motions while retaining the scalar renewal formula.

\subsection{An eight-word counterexample to COHATO}
\label{sup:small-example}

Take $m=2$ and the eight six-letter words in
Table~\ref{sup:small-table}. Give each word probability equal to its
listed weight divided by $32$. Every round lasts $3/2$, so
synchronization is automatic.

\begin{table}[ht]
\centering
\caption{An eight-word distribution. Each letter lasts $1/4$ and the weights
sum to $32$.}\label{sup:small-table}
\begin{tabular}{crr@{\qquad}crr}
\toprule
Index&Word&Weight&Index&Word&Weight\\
\midrule
1&\texttt{++++--}&7&5&\texttt{++++++}&6\\
2&\texttt{+++-++}&3&6&\texttt{+-+---}&2\\
3&\texttt{++----}&6&7&\texttt{+--+-+}&3\\
4&\texttt{+--++-}&4&8&\texttt{+-+--+}&1\\
\bottomrule
\end{tabular}
\end{table}

Let $A_{ij}$ be the mean time spent in a round with words $i,j$ and
$B_{ij}$ its failure probability, averaging over both fair headings and
the uniform offset. The relative-range formula yields the integer
matrices $32A$ and $4B$ in Appendix~\ref{sup:small-kernel-details}.
The integrals are exact because the survival probabilities are affine
on each quarter-step. Writing $w=(7,3,6,4,6,2,3,1)^{\mathsf T}$, direct multiplication gives
\[
 w^{\mathsf T}(32A)w=21538,
 \qquad w^{\mathsf T}(4B)w=422.
\]
Thus the expected time spent in a round and its probability of failure are
\[
 a_* = \frac{10769}{16384},\qquad
 q_* = \frac{211}{2048}.
\]
Corollary~\ref{sup:quarter-regeneration} proves the following explicit
strict comparison.

\begin{proposition}[Eight-word upper bound]\label{sup:eight-word}
The strategy in Table~\ref{sup:small-table} has mean meeting time
\begin{equation}\label{sup:eight-value}
 \mathbb E\tau=\frac{979}{1336}
 =\frac34-\frac{23}{1336}<\frac34.
\end{equation}
Consequently COHATO does not minimize the symmetric rendezvous value
on the unoriented circle.
\end{proposition}

\subsection{Selecting words and optimizing their probabilities}
\label{sup:best-law}
A directional derivative of the expected meeting time supplies a criterion
for selecting compatible new trajectories. Work either on all cells or
on their reflection orbits, using the corresponding initial law $\pi$.
For this subsection use the expected round-time vector $a$ evaluated at
the cell midpoints, and the failure transition matrix $Q$ in the chosen representation (bars suppressed for the reduced one).
In the unreduced representation $a(w,z;r)$ is the vector of the
$a_i(w,z;r)$, and $Q(w,z)$ is the matrix of the $Q_{ij}(w,z)$.
Write the expected meeting time for this finite law as $J(p)=\pi^{\mathsf T}(I-Q(p))^{-1}a(p)$.
For a candidate word $w$, average its round times and transitions against the current
law $p$: $a_w=\sum_z p_z a(w,z;1/2)$ and
$Q_w=\sum_z p_z Q(w,z)$, with the same reduction when applicable.
A word is compatible with $p$ if it is compatible with every word in
its support. Let $\delta_w$ be the probability mass at $w$.

\begin{proposition}[Derivative of the expected meeting time]\label{prop:pricing}
Let $p$ be a compatible word distribution with $\rho(Q)<1$ and initial
cell or orbit law $\pi$ (uniform fractional coordinate within each cell, or
midpoint evaluation). Write $V=(I-Q)^{-1}a$. Set
$\eta^{\mathsf T}=\pi^{\mathsf T}(I-Q)^{-1}$, the vector of expected
visits to the renewal states.
For a compatible new word $w$, define
$p_\varepsilon=(1-\varepsilon)p+\varepsilon\delta_w$ and write
$J'(0)$ for the derivative of $J(p_\varepsilon)$ at $\varepsilon=0$. Then
\begin{equation}\label{eq:derivative}
 J'(0)=2\eta^{\mathsf T}(a_w+Q_wV-V).
\end{equation}
\end{proposition}
\begin{proof}
The expected round times and transition probabilities are quadratic in the common distribution.
Thus $a'(0)=2(a_w-a)$ and $Q'(0)=2(Q_w-Q)$.
Differentiate $(I-Q)V=a$ and premultiply by
$\pi^{\mathsf T}(I-Q)^{-1}$; use $a+QV=V$.
\end{proof}

A negative value of the derivative in \eqref{eq:derivative} gives a strict
improvement for sufficiently small positive rational $\varepsilon$. Compatibility and the strict spectral
condition ensure feasibility and finiteness in a neighborhood of the
current law. The derivative accounts for both the expected time spent in the first round
and the distribution retained after failure.

The same differentiation gives, for any feasible signed change $d$ in
word probabilities with $\sum_w d_w=0$,
\begin{equation}\label{eq:full-derivative}
 DJ(p)[d]=\eta^{\mathsf T}\bigl(Da(p)[d]+DQ(p)[d]V\bigr).
\end{equation}
For fixed $V,\eta$ evaluated at $p$, the quadratic function
$q\mapsto\eta^{\mathsf T}(a(q)+Q(q)V)$ on the probability simplex has
this same derivative at $p$. It permits simultaneous changes to many
word probabilities. For either of the symmetric bilinear maps $K$
underlying $a$ and $Q$, an exact update is
\[
 K(p+d,p+d)=K(p,p)+2K(p,d)+K(d,d).
\]
These identities guide the selection of trajectories and the optimization
of their probabilities. The construction uses changes to prefixes and
reversal times, simultaneous transfers of probability to modified words,
and optimization of probabilities over the retained support. The final
probabilities are rational; the renewal equation is evaluated directly
for the resulting law.

\subsection{An explicit repeating strategy}

Set $m=64$ and let every word have 768 letters, giving a step duration
$1/128$ and a round duration of six. The file
\texttt{anc/final/word\_distribution.txt} lists 8,615 words with positive
integer weights summing to $D=10^{12}$. At each round each player
independently samples a word according to these weights and a fair
physical direction. All words have the same duration, so unsuccessful
rounds restart simultaneously. Reflection pairs cells $i$ and $63-i$;
each of the 32 resulting classes has initial probability $1/32$.

\begin{table}[ht]
\centering\small
\caption{Parameters of the repeating strategy. Times are normalized by
circumference; the last three entries are rounded for display.}
\label{sup:law-summary}
\begin{tabular}{lr}\toprule
Number of words & 8,615\\
Step duration & $1/128$\\
Round duration & $6$\\
Sum of integer weights & $10^{12}$\\
Offset cells & 64\\
Expected time spent in first round & \FirstRoundCost\\
Probability of failure in first round & \FirstRoundFailure\\
Largest failure-transition row sum & \MaxRowSum\\\bottomrule
\end{tabular}
\end{table}

\begin{theorem}[Explicit upper certificate]\label{sup:best-upper}
The common independent word distribution above has expected meeting time
\begin{equation}\label{sup:best-value}
 U=\frac1{32}\mathbf1^{\mathsf T}(I-\bar Q)^{-1}\bar a
   =\UpperDecimal\ldots.
\end{equation}
In particular $R_{\rm sym}(L)\le UL<\UpperDisplay L$.
\end{theorem}
\begin{proof}
The integer procedure in Appendix~\ref{sup:integer-verification}
computes $\bar a,\bar Q$ exactly. The largest row sum is less than
$0.000134$, so Theorem~\ref{sup:renewal} applies. Rational Gaussian
elimination gives the exact value stored in
\texttt{anc/final/upper\_value.json}; cross-multiplication verifies the
stated strict upper comparison.
\end{proof}

\subsection{Quantitative approximation of the path-law problem}
\label{sec:approximation}

Fresh COHATO gives expected remaining meeting time $3/4$ from every
nonzero offset. Thus finite prefixes can be extended to complete strategies
with a known expected remaining time. Let $R_{\le1}$ and $R_{\rm unit}$ denote
the unit-circle infima for speed at most one and speed exactly one,
respectively (so $R_{\rm unit}=R_{\rm sym}(1)$). Let $V_H$ be the infimum of the truncated expected meeting time
in~\eqref{eq:truncated-variational}. For $H=N\delta$, $N$ a positive
integer, let $W_{H,\delta}$ be the minimum of the same truncated expected meeting time
on the simplex of all $N$-letter words with step duration $\delta$ and
velocities $\pm1$. The headings remain fair; the word distribution specifies only
a prefix, not a complete infinite trajectory.

\begin{theorem}[Finite-prefix approximation]\label{thm:approximation}
The speed-at-most-one and unit-speed infima agree; write their common
value as $R=R_{\rm sym}(1)$. For every $H>0$ and $H=N\delta$,
\begin{align}
 (1-e^{-4H/3})R &\le V_H\le R,\label{eq:horizon-error}\\
 V_H&\le W_{H,\delta}\le V_H+4H\delta,\label{eq:grid-error}\\
 W_{H,\delta}-4H\delta&\le R\le
 \frac{W_{H,\delta}}{1-e^{-4H/3}}.\label{eq:finite-approx}
\end{align}
The speed-at-most-one problem attains its infimum. No assertion of
attainment in the nonclosed unit-speed class is needed.
\end{theorem}
\begin{proof}
\emph{Horizon approximation.} For a prefix law write $a(t)=\int_0^t S(s)\,ds$. Switching both players
at a common deterministic time $t$ to fresh COHATO gives mean
$a(t)+(3/4)S(t)$, irrespective of the distribution of surviving offsets.
With $c=3/4$, absolute continuity of $a$ gives
\[
 \int_0^H e^{t/c}(a(t)+cS(t))\,dt=c e^{H/c}a(H).
\]
The minimum expected meeting time over these switch times is at most the weighted average
$a(H)/(1-e^{-H/c})$. In particular, for unit-speed grid prefixes this
proves $R_{\rm unit}\le W_{H,\delta}/(1-e^{-H/c})$.

\emph{Path approximation.} For any $1$-Lipschitz prefix $f$, the function $u_f(t)=(f(t)+t)/2$
is nondecreasing and $1$-Lipschitz. Set
\[
 n_k=\left\lfloor u_f(k\delta)/\delta+\tfrac12\right\rfloor,
 \qquad g(k\delta)=2\delta n_k-k\delta.
\]
Successive $n_k$ differ by zero or one. The polygonal interpolation
$g$ is a unit-speed grid word, and the endpoint error is at most
$\delta$. On each interval $[k\delta,(k+1)\delta]$, $f-g$ is monotone, so its uniform error is also
at most $\delta$. Apply this measurable rounding map independently to
the two nominal paths. Each relative path changes by at most $2\delta$
in uniform norm, and each capped range by at most $4\delta$. The
kernel formula then bounds the change in truncated expected meeting time
by $4H\delta$.
Taking infima gives~\eqref{eq:grid-error}.

Now let $\delta=H/N\downarrow0$ at fixed $H$. The switch bound yields
$(1-e^{-4H/3})R_{\rm unit}\le V_H$. Since $V_H\le R_{\le1}\le R_{\rm unit}$,
letting $H\to\infty$ proves equality of the infima and
\eqref{eq:horizon-error}--\eqref{eq:finite-approx}.
\emph{Attainment.} For the speed-at-most-one class, the usual compactness
argument (cf. Alpern~\cite{alpern2002survey}) applies: the space of $1$-Lipschitz paths
starting at zero is compact in the topology of local uniform
convergence, by Arzel\`a--Ascoli and a diagonal argument. Its space of
probability measures is compact for weak convergence. Each truncated
kernel is bounded and continuous by the range formula, and the full
objective is the increasing supremum of its truncated objectives.
It is therefore lower semicontinuous and attains its finite infimum.
\end{proof}

The grid minima provide convergent lower bounds; their exponential support
size motivates the moment certificates below. A finite distribution on
complete deterministic paths cannot have finite expected meeting time:
identical path and orientation choices leave a nonzero offset unchanged.

Recall that a real symmetric matrix $M$ is copositive if
$x^{\mathsf T}Mx\ge0$ for every entrywise nonnegative $x$.
\begin{corollary}[Copositive criterion]\label{cor:copositive}
An admissible strategy of finite mean $J$ is globally optimal if and
only if for every finite collection of unit-speed prefixes of common
duration $T$, the matrix with entries
$K_T(f_i,f_j)+(3/4)S_T(f_i,f_j)-J$ is copositive.
\end{corollary}
\begin{proof}
The matrix before subtracting $J$ gives the expected meeting times
with fresh COHATO continuation. Nonnegativity on the probability
simplex is equivalent to copositivity by homogeneity. Necessity is
immediate, and sufficiency follows from Theorem~\ref{thm:approximation}:
these finite-prefix strategies approximate $R$ arbitrarily closely.
\end{proof}

\subsection{Approximation and attainment of finite-support renewals}
\label{sec:renewal-structure}

A common-duration renewal strategy chooses independently at each round
one of at most $N$ nominal paths of duration $H>0$ and a fair direction.
The paths need not be words on a grid. Let $R_N$ be the infimum of expected meeting time over such unit-speed
strategies on the unit circle; here
$N$ counts nominal paths before the direction is drawn. Let
$R=R_{\rm sym}(1)$. By Theorem~\ref{thm:single-trajectory}, $R_1=3/4$.

\begin{lemma}[Support-preserving unit-speed approximation]\label{lem:renewal-unit}
For a finite-support renewal of speed at most one and any $\delta>0$,
there is a unit-speed renewal with the same round duration, probabilities,
and support-size bound, whose meeting time under a common coupling is
at most the original meeting time plus $\delta$.
\end{lemma}
\begin{proof}
Given finitely many paths of duration $H$,
partition $[0,H]$ into intervals of length at most $\delta>0$. In each
interval retain a time attaining each minimum and maximum of each of
the finitely many relative paths $f_i\pm f_j$. Take the common refinement
with the partition endpoints. Replace each individual path between
successive retained times by a unit-speed path with the same endpoints
(one reversal suffices). At the end of each original partition interval,
every replacement relative path has visited every relative position
visited by the original pair during that interval: it attains both
original extrema, and its image is an interval. The round-end
positions are identical. Using the same choices of trajectories and
signs in all rounds, the first meeting times therefore satisfy
\begin{equation}\label{eq:renewal-unit-approx}
 \tau_\delta\le\tau+\delta.
\end{equation}
The probabilities, duration, and bound on support size are unchanged.
\end{proof}

\begin{theorem}[Finite-support renewal approximation and attainment]
\label{thm:renewal-approximation}
For every $N\ge1$, the infimum $R_N$ is unchanged if speed at most one
is allowed, and in that relaxed class it is attained. Moreover,
\begin{equation}\label{eq:renewal-rate}
 R_1\ge R_2\ge\cdots\downarrow R,\qquad
 R_N-R=O(\log N/N).
\end{equation}
For $0<\epsilon<1/2$, expected meeting time at most $R+\epsilon$
is achievable by unit-speed renewal with
$O(\epsilon^{-1}\log(1/\epsilon))$ nominal paths and common duration
$O(\log(1/\epsilon))$.
\end{theorem}

\begin{proof}
Lemma~\ref{lem:renewal-unit} proves equality of the two infima.
For attainment with speed at most one, it suffices to exclude limiting
round durations zero and infinity along a sequence of bounded expected
meeting times. If $p$ is the distribution on nominal paths, the
probability of choosing the same nominal path and same physical sign
in one round is $c=\frac12\sum_i p_i^2\ge1/(2N)$. This event preserves
any nonzero offset. Thus $S(kH)\ge c^k$, and integration yields
\begin{equation}\label{eq:large-duration}
 J\ge Hc/(1-c)\ge H/(2N-1).
\end{equation}
For small $H$, the relative displacement $M_k$ at round boundaries is
a martingale with independent mean-zero increments of variance at most
$2H^2$: each player's signed round displacement is centered and has
absolute value at most $H$. Fix an initial offset $x\in(0,1)$ and let
$K$ be the index of the round containing the first meeting, continuing
both paths to that round's end. For finite expected meeting time,
$\E K<\infty$, and the stopped second-moment identity gives
$\E M_K=0$ and $\E M_K^2\le2H^2\E K$ (first stop at $K\wedge n$
and use convergence in $L^2$). At meeting, the relative displacement
first exits $(x-1,x)$; the remaining displacement in that round has
absolute value at most $2H$. For $2H\le x\le1-2H$, it follows that
\[
 (M_K-(x-1+2H))(M_K-(x-2H))\ge0.
\]
Taking expectations gives $\E M_K^2\ge(x-2H)(1-x-2H)$. Since
$\tau\ge H(K-1)$, integration over the uniform offset gives
\begin{equation}\label{eq:small-duration}
 J\ge \frac{(1-4H)^3}{12H}-H,\qquad 0<H\le1/4.
\end{equation}
The argument applies for almost every offset if $J<\infty$; the bound
is automatic if $J=\infty$. Hence a minimizing sequence (COHATO gives
$R_N\le3/4$) has durations in a compact subset of $(0,\infty)$.
Rescale time in every nominal path to $[0,1]$, pad with zero-probability
paths if necessary, and apply Arzel\`a--Ascoli and simplex compactness.
The limit paths have speed at most one in their limiting duration.
For each finite time horizon, the complete concatenated paths converge
uniformly under coupled round choices and signs: durations converge to
a positive limit, and the paths are uniformly Lipschitz. The bounded
continuous truncated kernel gives convergence of the truncated means.
The full mean is lower semicontinuous as their supremum, proving attainment.

It remains to establish the rate. Let $n\ge2$, take a unit-speed law
with mean at most $R+1/n$, and set $T=(3/4)\log n$. By the switching
argument in Theorem~\ref{thm:approximation}, some $t\le T$ gives a
strategy switching permanently to COHATO at $t$ with mean at most
$(R+1/n)/(1-1/n)$. Append $m=\lceil2\log_2 n\rceil$ half-tours to its
prefix at $t$, obtaining a prefix law of duration $H=t+m/2$. Denote
its truncated mean and failure probability by $a_H,S(H)$. Then
\[
 a_H+\tfrac34S(H)\le\frac{R+1/n}{1-1/n},\qquad S(H)\le2^{-m}.
\]
For any prefix law of duration $H$, append one fresh COHATO half-tour
and repeat the entire round. By Theorem~\ref{thm:equalizer}, from any
nonzero offset the appended half-tour has expected elapsed time $3/8$
and fails with probability $1/2$. The expected remaining time at a
round boundary is uniformly bounded by $2H+3/4$. Thus the mean from a
uniform offset is at most
\begin{equation}\label{eq:renewal-prefix-majorant}
 a_H+(H+3/4)S(H).
\end{equation}
This is the quadratic functional with kernel
$K_H+(H+3/4)S_H\in[0,2H+3/4]$. An empirical law on $n$ independent
prefix draws has expected value of this functional at most its original
value plus $(2H+3/4)/n$, since the $n(n-1)$ off-diagonal index pairs
have the original law. Choose an empirical law attaining this upper
bound. The extra fair half-tour can be included in at most $2n$ nominal
paths, and the round begins with a fresh fair direction; reflecting a
prefix does not change its law after this direction is drawn. Its
mean is bounded by
\[
 R_{2n}\le\frac{R+1/n}{1-1/n}+H2^{-m}+\frac{2H+3/4}{n},
 \qquad H\le\tfrac34\log n+\tfrac12\lceil2\log_2 n\rceil.
\]
As $R_N\ge R$ and $R_N$ is nonincreasing, this proves
\eqref{eq:renewal-rate} and the stated approximation guarantee.
\end{proof}

\subsection{Optimality under reweighting supported histories}
\label{sec:history-optimality}

For this subsection, absorb each fair round direction into its nominal
trajectory and use the resulting reflection-symmetric distribution $p$
on distinct signed paths. Signs here are expressed in a player's
private orientation, not a common physical reference. A history of
length $k$ is a sequence of $k$ supported signed paths. Let $B_k$ be
the symmetric matrix whose $(u,v)$ entry is the expected meeting time
when the players execute histories $u,v$ and then independently return
to the original renewal strategy, with the uniform initial offset and
unknown physical orientations averaged. If $J<\infty$ is the renewal
mean, all entries are finite: each supported history has positive
probability in the original strategy.

\begin{proposition}[Necessary history conditions]\label{prop:history-tests}
If the renewal strategy is globally optimal, then for every $k\ge1$,
\begin{equation}\label{eq:history-tests}
 B_kp^{\otimes k}=J\mathbf1,\qquad
 B_k-J\mathbf1\mathbf1^{\mathsf T}\succeq0.
\end{equation}
\end{proposition}
\begin{proof}
Replacing the distribution of the initial $k$ signed choices by any
common distribution $q$ on the histories, followed by the same renewal
continuation, gives mean $q^{\mathsf T}B_kq$. The product distribution
$p^{\otimes k}$ is in the relative interior of this simplex and has
mean $J$. First-order optimality gives the first identity and
second-order optimality gives nonnegative quadratic forms on the
zero-sum subspace. Subtracting $J\mathbf1\mathbf1^{\mathsf T}$ gives a
matrix annihilating $p^{\otimes k}$; its quadratic form on any vector
is therefore its quadratic form on the vector's zero-sum component.
This proves the second assertion. Conversely, these two conditions imply
$q^{\mathsf T}B_kq\ge J$ for every distribution $q$ on the length-$k$
histories. They therefore characterize optimality under arbitrary
reweighting of those histories (with the continuation fixed).
\end{proof}

\begin{theorem}[Supported histories do not characterize optimality]
\label{thm:history-obstruction}
There is a reflection-symmetric unit-speed renewal strategy on at most
18 signed trajectories of duration two, with mean
$0.74645<J_*<0.746455$, satisfying both conditions
\eqref{eq:history-tests} at every order. It is not globally optimal.
\end{theorem}
\begin{proof}
First suppose a collection of distinct signed paths satisfies
\begin{equation}\label{eq:separating-family}
 \osc_{[0,H]}(f_i-f_j)\ge1\quad(i\ne j).
\end{equation}
For a fixed shared physical orientation, let $A_{ij}$ be the truncated
mean of the pair, integrated over a uniform initial offset, so
$A_{ii}=H$. By \eqref{eq:separating-family}, distinct paths always meet
within a round, and identical paths preserve the initial offset. A
common independent distribution $p$ has mean
\begin{equation}\label{eq:diagonal-renewal}
 J(p)=\frac{p^{\mathsf T}Ap}{1-p^{\mathsf T}p}.
\end{equation}
A reflection-symmetric $p$ gives the same mean on the unoriented circle.

Take the nine suffix words in Appendix~\ref{app:history-example},
preceding each by a straight half-tour. Include their reflections. The appendix verifies
\eqref{eq:separating-family}, the matrix $A$, and a reflection-symmetric
minimizer $p_*$ of \eqref{eq:diagonal-renewal} over all distributions on
this family, with the stated bounds on $J_*$. Restrict to its positive
support. The matrix $C_1=A+J_*I-J_*\mathbf1\mathbf1^{\mathsf T}$ has
nonnegative quadratic form on the simplex and vanishes at $p_*$.
The same first- and second-order argument as in
Proposition~\ref{prop:history-tests} gives $C_1\succeq0$ and $C_1p_*=0$.

For the histories of $k$ signed paths, temporarily fix a common physical
orientation and let $D_k$ be their mean matrix with renewal continuation.
Put $E_k=\mathbf1\mathbf1^{\mathsf T}$ on histories of length $k$,
$D_0=[J_*]$, and $C_k=D_k-J_*E_k$. A pair of different first choices
meets in the first round; a pair of identical choices leaves the offset
unchanged. Hence
\[
 D_{k+1}=A\otimes E_k+I\otimes D_k,\qquad
 C_{k+1}=C_1\otimes E_k+I\otimes C_k.
\]
By induction, $C_k\succeq0$ and $C_kp_*^{\otimes k}=0$ for every $k$.
Let $P_k$ be the permutation reflecting every path in a history.
Reflection of both histories preserves $D_k$, so $C_k$ commutes with
the orthogonal projection $P_k^+=(I+P_k)/2$. Averaging the unknown
relative orientation gives
$B_k-J_*E_k=P_k^+C_kP_k^+\succeq0$; the product law is reflection
invariant, so the first identity in \eqref{eq:history-tests} holds too.
Finally, Proposition~\ref{sup:eight-word} gives a strictly smaller
mean, proving suboptimality.
\end{proof}

When only identical choices survive, optimality on a fixed support
propagates to all history lengths. An unrestricted test must therefore
allow new trajectories, as in Corollary~\ref{cor:copositive}.

\subsection{A restriction on optimal renewals containing straight paths}

\begin{proposition}[Straight paths in an optimal renewal]
\label{prop:straight-exclusion}
Suppose a globally optimal common-duration renewal strategy with a
finite reflection-symmetric signed support contains a straight unit-speed
path with positive probability. Then every supported path $f$ satisfies
$H-|f(H)|=0$ or $H-|f(H)|\ge1$. In particular $H\ge1$.
\end{proposition}
\noindent The proof is in Appendix~\ref{app:straight-exclusion}.

\section{Geometric lower bounds on survival and early meeting times}
\label{sec:early-energy}

The lower analysis begins with two deterministic and distributional inequalities. They hold before introducing any finite endpoint classification.

\subsection{Range, variation, and a bound for a shared orientation}

\begin{lemma}[Range and terminal displacement]\label{geom:range-lemma}
A continuous path $r$ of bounded variation, starting at zero, satisfies
\begin{equation}\label{geom:range-variation}
 2\osc_{[0,t]}r\le\TV_{[0,t]}r+|r(t)|.
\end{equation}
\end{lemma}
\begin{proof}
Write the maximum and minimum as $M\ge0$ and $m\le0$, and the
terminal value as $z$. If the path visits $m$ before $M$, its variation
is at least $-m+(M-m)+(M-z)=2(M-m)-z$.
If it visits $M$ before $m$, the analogous bound is
$2(M-m)+z$. Either order gives \eqref{geom:range-variation}.
\end{proof}

In the auxiliary directed-circle model both physical displacements are
measured in a shared orientation, and the two players independently sample
one common law of such displacements. The initial relative offset remains
uniform. The bound below holds for this auxiliary model, hence also when
physical displacements arise by independently reflecting nominal paths.

\begin{lemma}[Survival bound for a shared orientation]\label{mod:baseline}
For two independent copies of any common directed path law of speed
at most one, with uniform relative offset on the unit circle,
\begin{equation}\label{mod:baseline-eq}
 S(t)\ge b(t):=\max\{1-t,\,3/4-t/2,\,0\}.
\end{equation}
The same bound holds in the unoriented model.
\end{lemma}
\begin{proof}
Let $F,G$ be the two directed paths. The inequality
$|a-b|\le1-ab$ on $[-1,1]^2$ and independence give
\[
 \mathbb E\TV(F-G)
 \le\int_0^t\bigl[1-(\mathbb EF'(s))^2\bigr]ds\le t.
\]
Thus the expected covered offset measure is at most $t$.

For the second bound, put
$\psi(d)=d/2-(d-1)_+$. If a relative path has variation $V$, range
$r$, and terminal absolute displacement $d$, then
\[
 \min(1,r)\le V/2+\psi(d).
\]
For $d\le1$ this follows from Lemma~\ref{geom:range-lemma}; for
$d\ge1$ it follows from $V\ge d$.
Let $\rho(x,y)$ be geodesic distance between $x,y$ modulo the circle
of circumference two. Directly from the two branches of $\psi$,
$\psi(|x-y|)\le\rho(x,y)/2$ for all real $x,y$.
For independent identically distributed points on that circle, set
$p(a)=\Pr(F(t)\pmod2\in[a,a+1))$, where the semicircle $[a,a+1)$ is
interpreted modulo two. The set of $a\in[0,2)$ for which that semicircle
contains exactly one of two fixed points has measure twice their distance. Consequently
\[
 \mathbb E\rho(F(t),G(t))
 =\int_0^2p(a)(1-p(a))\,da\le\frac12.
\]
The covered measure is therefore at most $t/2+1/4$.
Taking the maximum of the resulting survival bounds and zero proves
\eqref{mod:baseline-eq}. The independent physical paths in the
unoriented model also form a common directed law after their fair
signs have been absorbed into the law.
\end{proof}

\subsection{A sharp bound on the expected meeting time truncated at one}

Set $h=1/2$. The half-time displacement deficit $D=h-|f(h)|$ is
the loss of absolute net displacement relative to straight motion at
unit speed up to $h$. Let its tail probability be
$q(s)=\Prb(D>s)$ on $[0,h]$, extended by zero for $s>h$.
For an independent copy $D'$, put
\begin{align}
 P&=\frac18\E\min(D,D')^2
   =\frac14\int_0^h s q(s)^2\,ds,\label{geom:cost-P}\\
 e&=\frac12\E\min(D,D')
   =\frac12\int_0^h q(s)^2\,ds,\qquad u=P+e^2.\label{geom:cost-u}
\end{align}
Here $P$ and $e$ are the scaled second and first moments, respectively,
of the minimum of two independent deficits. The following quantity improves
the lower bound obtained using $u$:
\begin{equation}\label{eq:v}
 v=2P+\frac18\int_0^h\int_0^h
              (q(s)+q(r)-1)_+^2\,ds\,dr.
\end{equation}
The quantities $u$ and $v$ are lower bounds on the excess of
$\E[\min\{\tau,1\}]$ above $9/16$, as shown below; neither is defined as
that actual excess.

\begin{theorem}[Bounds on survival during the first unit of time]\label{thm:early}
Every admissible common independent path law satisfies
\begin{equation}\label{eq:early}
 \int_0^1 S(t)\,dt\ge\frac9{16}+v,
 \qquad u\le v\le\frac3{32}.
\end{equation}
More precisely, for $1/2\le t\le1$ and $k=2t-1$,
\begin{equation}\label{eq:pointwise}
 S(t)\ge\frac34-\frac t2+\mathcal E(k),
\end{equation}
where
\begin{equation}\label{eq:energy-profile}
 \mathcal E(k)=
 \frac12\int_k^h q(s)^2\,ds
 +\frac14\int_0^k(q(s)+q(k-s)-1)_+^2\,ds.
\end{equation}
The first integral is interpreted as zero when $k\ge h$. We call
the first and second integrals the exterior and central terms,
respectively, because they arise from the exterior intervals and the
central interval of the paired endpoint distribution in the proof.
\end{theorem}

\begin{proof}
By Lemma~\ref{geom:range-lemma}, the range is bounded by half the
sum of total variation and absolute terminal displacement.
For $D_t=t-|f(t)|$ and the corresponding deficit $D'_t$ of the
independent path $g$, applying this inequality to $f-g$ and $f+g$
and using the sum of their variations gives
\[
 S(t)\ge1-t+\frac12\E\min(D_t,D'_t).
\]
Speed at most one implies
$D_t\ge(D-2(h-t))_+$ for $0\le t\le h$. Consequently
\begin{equation}\label{eq:first-half}
 \int_0^h S(t)\,dt\ge\frac38+P.
\end{equation}

For $h\le t\le1$, let $X_t=|f(t)|$ and let $H_t(x)=\Prb(X_t\le x)$ be its cumulative distribution function.
Let $f_{\rm ph},g_{\rm ph}$ be independent physical displacement paths, so their laws are symmetric
under reflection and $\E f_{\rm ph}'(s)=0$ almost everywhere. The inequality
$|a-b|\le1-ab$ for $a,b\in[-1,1]$ gives $\E\TV(f_{\rm ph}-g_{\rm ph})\le t$.
For $d\in[0,2]$, set $\psi(d)=d/2-(d-1)_+$. If $\rho$ denotes
geodesic distance on the auxiliary circle of circumference two, then
$\psi(|f_{\rm ph}(t)-g_{\rm ph}(t)|)=\rho(f_{\rm ph}(t),g_{\rm ph}(t))/2$. From \eqref{geom:range-variation},
\[
 \min(1,\osc(f_{\rm ph}-g_{\rm ph}))
 \le\frac12\TV(f_{\rm ph}-g_{\rm ph})+\frac12\rho(f_{\rm ph}(t),g_{\rm ph}(t)).
\]
Thus $S(t)\ge1-t/2-\E\rho/2$.

For the semicircle $[x,x+1]$ on that auxiliary circle, let $p(x)$ be
the probability that the terminal physical displacement of one player
lies in it, modulo two. Integrating over semicircles containing exactly
one of the two displacements gives
$\E\rho=\int_0^2p(x)(1-p(x))\,dx$.
For almost every $x\in[0,1]$,
\[
 p(x)=1-\frac{H_t(x)+H_t(1-x)}2.
\]
The complement relation $p(x+1)=1-p(x)$ therefore yields
\begin{equation}\label{eq:cdf-energy}
 S(t)\ge\frac34-\frac t2
 +\frac14\int_0^1[H_t(x)+H_t(1-x)-1]^2\,dx.
\end{equation}
Atoms have no effect on these integrated identities.

Reachability gives $X_t\le t-D$, hence $H_t(x)\ge q(t-x)$.
On $x\in[0,1-t]$, the other CDF value is one; its reflected
interval gives the same contribution. These two exterior intervals
contribute $\frac12\int_k^h q(s)^2\,ds$ to \eqref{eq:cdf-energy}.
On $x\in[1-t,t]$, use $s=t-x$ and the nonnegative lower part of
$q(s)+q(k-s)-1$. This gives the second term in
\eqref{eq:energy-profile} and proves \eqref{eq:pointwise}.

Integrating with $dt=dk/2$, the exterior term contributes $P$;
the central term contributes the double integral in \eqref{eq:v}.
Combining with \eqref{eq:first-half} proves \eqref{eq:early}.
The upper bound $v\le3/32$ follows from $q\le1$.
The inequality $v\ge u$ follows from the variance identity below.
\end{proof}

\subsubsection{Quantile variance representation}

\begin{theorem}[Quantile variance identity]\label{thm:variance}
Let $Q_D$ be the increasing quantile function of $D$ (the generalized
inverse of its cumulative distribution function), and let
$(A,B,C)$ have the uniform distribution on
$\{(a,b,c)\ge0:a+b+c=1\}$. Then
\begin{align}
 v-u
 &=\frac1{16}\Var(Q_D(A)+Q_D(B))\label{eq:variance1}\\
 &=\frac1{16}\Var(\min(D,D'))
   +\frac1{48}\Var(Q_D(A)+Q_D(B)+Q_D(C)).\label{eq:variance2}
\end{align}
Consequently
\begin{equation}\label{eq:variance-cut}
 v\ge\frac32P+\frac34e^2\ge u.
\end{equation}
Moreover, $v=u$ exactly when $D$ is almost surely constant.
The first inequality in \eqref{eq:variance-cut} is attained whenever
$D$ is uniform on an interval, including a point mass.
\end{theorem}

\begin{proof}
The marginal density of $A$ is $2(1-a)$, so $Q_D(A)$ has the law
of $M=\min(D,D')$. Layer cake on the triangle $a+b\le1$ gives
\[
 \E[Q_D(A)Q_D(B)]
 =\int_0^h\int_0^h(q(s)+q(r)-1)_+^2\,ds\,dr.
\]
Indeed $\Prb(A>x,B>y)=(1-x-y)_+^2$.
Thus, writing $m=\E Q_D(A)=2e$,
\[
 v-u=\frac{
 \E Q_D(A)^2+\E[Q_D(A)Q_D(B)]-2m^2}{8},
\]
which is \eqref{eq:variance1}. For any exchangeable triple $X,Y,Z$,
\[
 \Var(X+Y)=\Var(X)+\frac13\Var(X+Y+Z).
\]
Apply this identity to the three quantiles and use
$\Var(M)=8P-4e^2$ to obtain \eqref{eq:variance2} and
\eqref{eq:variance-cut}. A nonconstant $D$ has a nonconstant
minimum of two independent copies, proving strictness of $v>u$.
If $Q_D(a)=d+wa$, then $Q_D(A)+Q_D(B)+Q_D(C)=3d+w$ is constant,
so the first inequality in \eqref{eq:variance-cut} is an equality.
\end{proof}

The improvement $v-u$ is invariant under translating the deficit law
and scales quadratically under dilations that keep its support in
$[0,1/2]$. For $D$ uniform on an interval of width $w$, it equals
$w^2/288$.

\subsubsection{A unit-speed family attaining the early theorem}

\begin{proposition}[Sharpness for nonconstant deficits]\label{prop:sharp}
Follow each letter of the three words
\[
 A=\texttt{++++++++},\qquad
 B=\texttt{++++----},\qquad
 C=\texttt{++----++}
\]
for time $1/8$. Give these prefixes probabilities
$(1/2,\,1/2-c,\,c)$, where $0\le c\le1/2$.
With an independent fair physical heading, this common unit-speed
prefix law satisfies
\[
 \Prb(D=1/2)=c,
 \qquad \int_0^1S(t)\,dt=\frac9{16}+\frac{c^2}{16}
 =\frac9{16}+v.
\]
Thus the coefficient $2$ of $P$ in the early theorem is sharp. This proves attainability of the full inequality on the truncated expected meeting time for this family, rather than only attainability of the endpoint correction alone.
\end{proposition}
\begin{proof}
The matrix $K$ of expected meeting times truncated at one for the three
prefixes in the stated order, averaging over the fair orientation signs
and uniform initial offset, is
\[
 K=\begin{pmatrix}
 5/8&1/2&1/2\\
 1/2&5/8&5/8\\
 1/2&5/8&11/16
 \end{pmatrix}.
\]
It follows either directly from first traversal of the four offset
cells or from \eqref{mod:survival-kernel}. Substituting the probability vector $p=(1/2,1/2-c,c)^{\mathsf T}$
gives $p^{\mathsf T}Kp=9/16+c^2/16$.
Here $q=c$ on $(0,1/2)$, so $P=c^2/32$ and the double integral
in \eqref{eq:v} vanishes. Any admissible common randomized
continuation can be appended at time one.
\end{proof}

\begin{corollary}[The truncated expected meeting time bound using $u$]\label{geom:early-cost}
Every admissible common independent law satisfies
\begin{equation}\label{geom:early-integral}
 \int_0^1S(t)\,dt\ge9/16+u.
\end{equation}
\end{corollary}
\begin{proof}
Theorem~\ref{thm:early} and Theorem~\ref{thm:variance} give $v\ge u$.
\end{proof}

\subsection{Sampled backtracking}
\label{sec:range-history}

The endpoint--variation inequality retains the final displacement and
the total variation of a relative path. Sampled intermediate positions
determine an additional quantity: variation that is forced to retrace
levels already visited. It will strengthen the endpoint-moment inequalities below.

Let $r:[0,T]\to\mathbb R$ be continuous and of bounded variation,
with $r(0)=0$. Write $V=\TV_{[0,T]}r$ and
$R=\osc_{[0,T]}r$. For a partition
$\pi=(0=t_0<t_1<\cdots<t_k=T)$, put
\[
 V_\pi=\sum_{j=1}^k|r(t_j)-r(t_{j-1})|,
 \qquad R_\pi=\max_j r(t_j)-\min_j r(t_j).
\]
Define the \emph{sampled backtracking} by
\begin{equation}\label{geom:backtracking-definition}
 B_\pi=\frac{V_\pi+|r(T)|}{2}-R_\pi.
\end{equation}

\begin{theorem}[Range with sampled backtracking]
\label{geom:sampled-range}
For every such path and partition,
\begin{equation}\label{geom:sampled-range-equation}
 0\le B_\pi,\qquad
 R\le R_\pi+\frac{V-V_\pi}{2}
      =\frac{V+|r(T)|}{2}-B_\pi.
\end{equation}
The quantity $B_\pi$ is nondecreasing under refinement.
For a nested sequence of partitions whose mesh tends to zero,
\[
 B_\pi\longrightarrow\frac{V+|r(T)|}{2}-R.
\]
\end{theorem}

\begin{proof}
Nonnegativity follows by applying
Lemma~\ref{geom:range-lemma} to the polygon through the sampled
positions. Insert a new sample between two consecutive samples.
If its value lies within the old sampled range, that range stays
fixed and the sampled variation cannot decrease. If it extends
the range by $d>0$, both neighboring values lie on its other side,
and the sampled variation increases by at least $2d$.
Thus $2R_\pi-V_\pi$ is nonincreasing under insertion.

Insert times at which the true minimum and maximum are attained.
The resulting partition $\pi'$ has $R_{\pi'}=R$ and
$V_{\pi'}\le V$. Hence
\[
 2R-V\le2R_{\pi'}-V_{\pi'}\le2R_\pi-V_\pi,
\]
which proves the range inequality and monotonicity of $B_\pi$.
Uniform continuity gives $R_\pi\to R$ along partitions of vanishing
mesh. To verify $V_\pi\to V$, fix any finite partition whose
variation is within $\varepsilon$ of $V$ and approximate its times
by times in the refining partitions. Continuity preserves its
variation in the limit; refinement can only increase variation.
Since $\varepsilon>0$ is arbitrary and $V_\pi\le V$, the claimed
limit follows.
\end{proof}

The correction is exact in the limit for each fixed path. This
pathwise statement separates two approximation questions: recovering
the range of a given trajectory and characterizing which moment
matrices arise from a common law on trajectories. The latter is a
separate realizability condition in a moment relaxation.

A speed constraint also gives a uniform range estimate. If $r$ is
$2$-Lipschitz and $|\pi|=\max_j(t_j-t_{j-1})$, every value of $r$
is within $|\pi|$ of the value at a nearest sampled time. Therefore
\begin{equation}\label{geom:uniform-range}
 R\le R_\pi+2|\pi|.
\end{equation}
Both \eqref{geom:sampled-range-equation} and
\eqref{geom:uniform-range} apply to relative rendezvous paths.

\subsubsection{Three segments and repeated level crossings}

For two segments with sampled values $(0,a,c)$,
$V_\pi=2R_\pi-|c|$, so $B_\pi=0$. Three segments are the first
case in which sampled positions force a positive correction.

\begin{proposition}[The three-segment identity]
\label{geom:three-segment}
For sampled values $(0,a,b,c)$,
\begin{align}
 B_\pi
 &=\dist\bigl(\conv\{0,b\},\conv\{a,c\}\bigr) 
       \label{geom:interval-gap}\\
 &=\bigl(\min\{a,c\}-\max\{0,b\}\bigr)_+
   +\bigl(\min\{0,b\}-\max\{a,c\}\bigr)_+ \notag\\
 &=\frac12\bigl(|a+c-b|-|a-c|-|b|\bigr)_+.
       \label{geom:signed-backtracking}
\end{align}
\end{proposition}

\begin{proof}
For a level $y$ other than the four sampled values, let $N(y)$ be
the number of the three polygon edges crossing it. Integrating
$N(y)$ gives $V_\pi$. Moreover, $N(y)$ is odd exactly when $y$
lies strictly between $0$ and $c$, and $N(y)>0$ exactly when $y$
lies inside the sampled range. Thus the integrand for
$(V_\pi+|c|)/2-R_\pi$ is one when $N(y)=3$ and zero otherwise.
Three crossings occur precisely when the even-indexed values
$0,b$ lie on one side of $y$ and the odd-indexed values $a,c$
lie on the other. Their set of levels is the gap between the two
intervals in \eqref{geom:interval-gap}.
Those intervals have centers $b/2$ and $(a+c)/2$ and radii
$|b|/2$ and $|a-c|/2$. The distance between them gives
\eqref{geom:signed-backtracking}.
\end{proof}

For example, the sampled positions $(0,1/3,0,1/3)$ have variation
one, terminal displacement $1/3$, and sampled range $1/3$.
The bound \eqref{geom:range-variation} alone is $2/3$, while $B_\pi=1/3$ recovers the exact
range of the interpolating polygon. Each level in $(0,1/3)$ is
crossed three times.

\section{Endpoint and velocity moment certificates}
\label{low:moments}

We introduce a single moment construction for one or several reference
times. Finite classes distinguish continuous endpoints, not grid paths.
All matrix inequalities are entrywise unless $\succeq0$ is used, and
$\langle A,B\rangle=\sum_{i,j}A_{ij}B_{ij}$. For a true strategy,
its moment variables satisfy the stated constraints; dropping rank-one
identities gives a relaxation for lower bounds.

\subsection{Moment construction at several times}
\label{low:moment-framework}
Choose $0=t_0<t_1<\cdots<t_K$ and reflect each nominal path if
necessary to make $f(t_1)\ge0$. Absorb this reflection into its independent
fair orientation sign; the physical law is unchanged. Cover the reachable
endpoint vectors by finitely many closed boxes with positive coordinate
widths, and assign each path to the first box containing its endpoint
vector. Denote the resulting disjoint measurable classes by $\mathcal C_i$,
$i=1,\ldots,n$, and their coordinate intervals by
$I_{k,i}=[\ell_{k,i},u_{k,i}]$. In particular, shared boundaries do not
cause double counting. Define the primitive quantities
\[
 p_i=\Prb(f\in\mathcal C_i),\qquad
 y_{k,i}=\E[f(t_k)\mathbf1_{\{f\in\mathcal C_i\}}],\qquad
 m_i(s)=\E[f'(s)\mathbf1_{\{f\in\mathcal C_i\}}].
\]
The latter two are expectations weighted by class membership, not
normalized conditional expectations.
For $p_i>0$ let $x_{k,i}=y_{k,i}/p_i$ be the conditional endpoint mean;
for $p_i=0$ take any vector in the box, since its class-pair contributions
vanish. Set $y_0=0$, $\delta_k=t_k-t_{k-1}$, and define
\begin{equation}\label{low:joint-moments}
 \begin{gathered}
 z=(p,y_1,\ldots,y_K),\quad W=zz^{\mathsf T},\quad
 W_{00}=Z=pp^{\mathsf T},\quad W_{0k}=R_k=py_k^{\mathsf T},\\
 W_{k\ell}=Y_{k\ell}=y_ky_\ell^{\mathsf T}\quad(k,\ell\ge1),\qquad
 H_k=\int_{t_{k-1}}^{t_k}m(s)m(s)^{\mathsf T}\,ds.
 \end{gathered}
\end{equation}
Here $H_k$ is the velocity Gram matrix on segment $k$ and $m(s)$
is the vector of the weighted mean velocities. The identities
$\int_{t_{k-1}}^{t_k}m=y_k-y_{k-1}$ and $|m_i|\le p_i$ hold by the
speed bound and Fubini's theorem. Set $R_0=0$ and $Y_{0k}=Y_{k0}=0$
for increment formulas only; these zero displacement products are not
the blocks $W_{0k}$.

The following constraints hold on the actual moments:
\begin{align}
 &W\succeq0,\quad Z\ge0,\quad \sum_{i,j}Z_{ij}=1,
 \label{low:joint-normalization}\\
 &\ell_{k,j}Z_{ij}\le (R_k)_{ij}\le u_{k,j}Z_{ij},\quad
 -\delta_kZ\le R_k-R_{k-1}\le\delta_kZ,
 \label{low:joint-box}\\
 &H_k\succeq
 (Y_{kk}+Y_{k-1,k-1}-Y_{k,k-1}-Y_{k-1,k})/\delta_k,
 \label{low:joint-energy-psd}\\
 &H_k\ge\pm(\Delta R_k+\Delta R_k^{\mathsf T})-\delta_k Z,\quad
 H_k\le\delta_k Z\pm(\Delta R_k-\Delta R_k^{\mathsf T}),
 \label{low:joint-energy-entry}
\end{align}
where $\Delta R_k=R_k-R_{k-1}$ and both choices of each sign are imposed.
The first two follow from the outer product and endpoint and speed
bounds. The third follows by integrating the outer product of
$m(s)-(y_k-y_{k-1})/\delta_k$ with itself. The last line follows by
integrating the four products $(p_i\pm m_i)(p_j\pm m_j)\ge0$.
The bounds on the endpoints and increments also give the nonnegative
linear expressions
\begin{equation}\label{low:six-slacks}
 y_{k,i}-\ell_{k,i}p_i,\quad u_{k,i}p_i-y_{k,i},\qquad
 \delta_kp_i\pm(y_{k,i}-y_{k-1,i}).
\end{equation}
For any two such expressions $a^{\mathsf T}z,b^{\mathsf T}z$,
$a^{\mathsf T}Wb\ge0$; the certificates use products of the endpoint
bounds and later-increment bounds (the first increment is already
bounded by the first endpoint interval).

For independent paths $f,g$ let
\[
 C_{k,ij}^{\pm}=\E\left[(1-\osc_{[0,t_k]}(f\pm g))_+
 \mathbf1_{\{f\in\mathcal C_i,\ g\in\mathcal C_j\}}\right].
\]
Thus $S(t_k)=\tfrac12\sum_{i,j}(C_{k,ij}^-+C_{k,ij}^+)$. Let
$\overline D_k^\pm$ be the class-pair expectation of the bilinear
interpolation of $|x\pm y|$ at the corners of
$I_{k,i}\times I_{k,j}$. Separate convexity makes this an upper
bound on the weighted absolute terminal relative displacement;
independence expresses it linearly in $Z,R_k,Y_{kk}$. Since
$|a\pm b|\le1\pm ab$ for $a,b\in[-1,1]$, the weighted relative
variation is at most $t_k Z\pm\sum_{r\le k}H_r$. The range bound
\eqref{geom:range-variation} therefore gives
\begin{align}
 0\le C_k^\pm&\le Z,\label{low:joint-survival}\\
 C_k^\pm&\ge(1-t_k/2)Z-\overline D_k^\pm/2
                  \mp\tfrac12\sum_{r\le k}H_r.\notag
\end{align}
This construction applies to every finite set of reference times.

\paragraph{Rational lower certificates.}
For a linear objective in these moments, subtract each scalar inequality
slack with a nonnegative rational multiplier, each matrix inequality
slack paired with a rational positive semidefinite multiplier, and add
arbitrary rational multiples of equalities. The resulting affine
Lagrangian is at most the objective on actual strategy moments. Any
certified lower bound on this affine expression on those moments is
therefore a valid lower bound; Appendix~\ref{low:verification} specifies
the finite residual calculations. This argument applies to all the
certificates below, without requiring the relaxation to be exact.

\subsection{One endpoint and the pointwise survival envelope}
\label{low:one-endpoint}

For $K=1$, take $t=t_1$ and ordered intervals $I_i=[\ell_i,u_i]$
covering $[0,t]$ with disjoint interiors and widths $w_i=u_i-\ell_i>0$.
Write $X=f(t)\ge0$, $y=y_1$, $R=R_1$, $Y=Y_{11}$, and $H=H_1$;
write $C^\pm=C_1^\pm$. These are the one-time quantities in
\eqref{low:joint-moments}. In addition to the general constraints, the
following specialized bounds are useful.
\begin{lemma}[Endpoint and velocity constraints]\label{low:single-constraints}
The one-time matrices satisfy
\begin{align}
 &Z\ge0,\quad \sum_{i,j}Z_{ij}=1,\quad
 \begin{pmatrix}Z&R\\R^{\mathsf T}&Y\end{pmatrix}\succeq0,
 \quad H-Y/t\succeq0,                                      \label{low:single-psd}\\
 &\ell_jZ_{ij}\le R_{ij}\le u_jZ_{ij},\qquad
 \ell_iR_{ij}\le Y_{ij}\le u_iR_{ij},                       \label{low:single-box}\\
 &R+R^{\mathsf T}-tZ\le H\le tZ-D^{\rm lo},                 \label{low:single-energy}\\
 &Y_{ii}\le(\ell_i+u_i)R_{ii}-\ell_i u_iZ_{ii},             \label{low:single-secant}
\end{align}
where
\[
 D^{\rm lo}_{ij}=\operatorname{sgn}(j-i)(R_{ij}-R_{ji}).
\]
\end{lemma}

\begin{proof}
The first line follows from \eqref{low:joint-normalization} and
\eqref{low:joint-energy-psd}; the next from the products of the endpoint
bounds. The integrated product inequalities give
$H_{ij}\ge R_{ij}+R_{ji}-tZ_{ij}$ and
$H_{ij}\le tZ_{ij}-|R_{ij}-R_{ji}|$.
The ordered intervals identify the absolute value with $D^{\rm lo}_{ij}$.
The last bound is $(y_i-\ell_i p_i)(u_i p_i-y_i)\ge0$.
\end{proof}

For independent paths $f,g$ reflected so their endpoints at $t$ are
nonnegative, write $X=f(t)$,
$X'=g(t)$ and put
\[
 D_{ij}=\mathbb E\bigl[|X-X'|
          \mathbf1_{\{f\in\mathcal C_i,\ g\in\mathcal C_j\}}\bigr].
\]

\begin{lemma}[Within-interval endpoint difference]\label{low:gini}
For $i\ne j$, $D_{ij}=D^{\rm lo}_{ij}$. On the diagonal,
\begin{equation}\label{low:gini-diagonal}
 D_{ii}\le
 \frac{2\bigl((\ell_i+u_i)R_{ii}-Y_{ii}
                  -\ell_i u_i Z_{ii}\bigr)}{w_i}.
\end{equation}
For an interval with prescribed mean, the bound on the expected absolute difference is sharp over all distributions supported
on that interval, independently of the convention for assigning shared
boundaries to classes.
\end{lemma}

\begin{proof}
The off-diagonal formula follows from the ordering of the endpoint
intervals. For the diagonal, condition on membership in the assigned class and let $m$ be the conditional
mean. The function $|x-y|$ is convex in each coordinate. Replacing each
coordinate by a random endpoint of $[\ell,u]$ with the same mean
therefore gives
\[
 \mathbb E|X-X'|
 \le \frac{2(m-\ell)(u-m)}{u-\ell}.
\]
This replacement preserves independence and attains the right side
when both conditional variables are supported on the interval's
endpoints. Multiplication by $p_i^2$ proves
\eqref{low:gini-diagonal}; the zero-mass case is immediate.
\end{proof}

Let $D^{\rm hi}$ have the right side of \eqref{low:gini-diagonal}
on its diagonal and $D^{\rm lo}_{ij}$ elsewhere. It bounds the weighted
absolute difference above; the weighted absolute sum is $R+R^{\mathsf T}$.

\begin{theorem}[One-time survival relaxation]\label{low:single-survival}
Every admissible common path law supplies matrices satisfying
\eqref{low:single-psd}--\eqref{low:single-secant}, $0\le C^\pm\le Z$,
and
\begin{align}
 C^-&\ge(1-t/2)Z-D^{\rm hi}/2+H/2,                         \label{low:single-minus}\\
 C^+&\ge(1-t/2)Z-(R+R^{\mathsf T})/2-H/2.                 \label{low:single-plus}
\end{align}
Consequently the minimum of
$\frac12\sum_{i,j}(C^-_{ij}+C^+_{ij})$ over these linear and
semidefinite constraints is a lower bound on $S(t)$.
\end{theorem}

\begin{proof}
Use the general survival inequality \eqref{low:joint-survival} with
$D^{\rm hi}$ in place of $\overline D_1^-$ and $R+R^{\mathsf T}$
in place of $\overline D_1^+$. The actual moments have objective $S(t)$;
minimization over the stated constraints gives the lower bound.
\end{proof}

\subsubsection{Pointwise survival envelope}
\label{low:envelope}

A lower bound on survival at a specified time can be transferred to
later times by scaling the actual paths. Suppose $S(t_i)\ge c_i$ for every admissible law.
For $t\ge t_i$, set $a=t_i/t$ and replace a nominal prefix by
$\widetilde f(s)=a f(s/a)$, $0\le s\le t_i$.
This is an admissible prefix, and its relative ranges are multiplied
by $a$. Since $\min(1,ar)\ge a\min(1,r)$ for $0<a\le1$,
\[
 1-c_i\ge1-\widetilde S(t_i)\ge a(1-S(t)).
\]
For $m$ such bounds, monotonicity and the scaling inequality give the
following lower bound on $S(t)$ at every time:
\begin{equation}\label{low:point-envelope}
 g(t)=\max\{b(t),\,g_1(t),\ldots,g_m(t)\},\qquad
 g_i(t)=
 \begin{cases}
 c_i,&t\le t_i,\\
 1-(1-c_i)t/t_i,&t\ge t_i,
 \end{cases}
\end{equation}
where $b$ is the directed-circle bound from
Lemma~\ref{mod:baseline}.
All integrals of $g$ over rational intervals are rational when the
times $t_i$ and bounds $c_i$ are rational.

The function $g$ used below combines bounds at the 28 times $t=k/32$,
$k=35,\ldots,62$. The certificates use 24 equal endpoint intervals,
except at $t=27/16$, where they use 16. Their rational data are
listed in the ancillary envelope manifest. Formula
\eqref{low:point-envelope} gives 59 nonzero affine pieces and
$g(t)=b(t)$ for $0\le t\le1$.

\subsection{Two endpoints and the deficit distribution}
\label{low:two-endpoints}

Take $K=2$, $t_1=h=1/2$, $t_2=T>h$, and write $X=f(h)\ge0$.
The reachable domain for the two signed endpoints is
\begin{equation}\label{low:reachable}
 \mathcal D=\{(x,y):0\le x\le h,\ |y-x|\le T-h\}.
\end{equation}
Apply the common moment construction to a rational rectangular cover
of $\mathcal D$, using the four endpoint slacks and the two slacks
for the second increment in \eqref{low:six-slacks}.
The quantities $u$ and $v$ depend on the deficit at the same first endpoint
used in the joint moment matrix. Recall $D=h-X$, and let $X'=g(h)$ and $D'=h-X'$ for the
independent second path. For an actual strategy define
\[
 \Pi_{ij}=\frac18\E\left[\min(D,D')^2
     \mathbf1_{\{f\in\mathcal C_i,\ g\in\mathcal C_j\}}\right],
 \qquad E=e^2.
\]
Then $\sum_{i,j}\Pi_{ij}=P$. Introduce $\mathcal U$ as a scalar
representing either $u$ or $v$, denoted by $\chi\in\{u,v\}$.
The relaxed constraints use $\Pi,E,\mathcal U$ as variables with
$0\le\Pi\le h^2 Z/8$, $0\le E\le h^2/4$, and
$0\le\mathcal U\le3/32$. The tangent inequality $x^2\ge2a x-a^2$ at a fixed point $a$ gives
linear inequalities in these variables and $W$ when applied to deficit
moments.

A second family of linear inequalities uses the deficit tail $q$.
For an interval $[a,b]$ not splitting any class's deficit interval,
$m_{ab}=\int_a^b q(s)\,ds=\E\min((D-a)_+,b-a)$ is linear in $z$,
with coefficient vector $w_{ab}$. Weighted Cauchy--Schwarz bounds
integrals of $q^2$ using $m_{ab}^2=w_{ab}^{\mathsf T}Ww_{ab}$.
Appendix~\ref{app:technical-moments} gives the exact inequalities for
both $u$ and $v$, using the identities of Section~\ref{sec:early-energy}.

\begin{corollary}[Two-time certificates]\label{low:conditional}
With $\chi\in\{u,v\}$, $\mathcal U=\chi$ on actual moments, and
$\omega\ge0$, a rational lower certificate of value $d$ for the objective
$\mathcal U+\frac{\omega}{2}\sum_{i,j}(C^-_{2,ij}+C^+_{2,ij})$
using the moment constraints and Appendix~\ref{app:technical-moments}
gives
\begin{equation}\label{low:conditional-bound}
 \chi+\omega S(T)\ge d
\end{equation}
for every admissible common law. For $\chi=u$, if no weighted-tail
inequalities are used, one may replace $\mathcal U$ by $\sum_{ij}\Pi_{ij}+E$.
\end{corollary}
This is the rational lower-certificate argument of
Section~\ref{low:moment-framework}, since the objective on actual moments
is $\chi+\omega S(T)$.

\subsubsection{Endpoint covers}
\label{low:refinement}

Rational subdivision lines can refine selected rectangles before constructing the
moments. Intersect each resulting cell with \eqref{low:reachable}
and tighten its coordinate bounds. Retain positive-area cells.
These operations preserve a closed cover of the full reachable
domain: away from the finitely many subdivision lines, every
interior point belongs to a retained cell. Such points are dense
in the closed parallelogram \eqref{low:reachable}, and a finite union
of retained closed rectangles contains their closure. Thus the
first-containing-rectangle rule also assigns every boundary point.

The initial partition for the two-time inequalities has endpoints
$0,1/4,1/2$. Selected rectangles are refined by rational subdivision lines. The
files containing survival bounds specify the covers, tangent parameters, tail
coefficients, and rational multipliers. Coverage is checked on every
open vertical slab of the rectangle arrangement and on every vertical
boundary. Section~\ref{sec:retained} specifies the individual inequalities retained in the final certificate.

\subsection{History constraints for endpoint moments}
\label{geom:history-moments}

Apply the moment construction with three times
$0<t_1<t_2<t_3=T$ and the same classes at all three times.
For one relative heading and a fixed class pair $i,j$, suppose
$[a_-,a_+]$, $[b_-,b_+]$, and $[c_-,c_+]$ enclose the three
relative sampled positions. Then
\begin{equation}\label{geom:box-backtracking}
\begin{split}
 \beta_{ij}={}&
 \bigl(\min\{a_-,c_-\}-\max\{0,b_+\}\bigr)_+\\
 &+\bigl(\min\{0,b_-\}-\max\{a_+,c_+\}\bigr)_+
\end{split}
\end{equation}
is a lower bound on $B_\pi$ for that pair. Write $\beta_{ij}^\pm$
for the two values obtained from the relative paths $f\pm g$. This follows immediately
from \eqref{geom:interval-gap} by moving each interval endpoint
toward the other interval.

Let
\[
 B^\pm_{ij}=\mathbb E\bigl[
 B_\pi(f\pm g)\mathbf1_{\{f\in\mathcal C_i,\ g\in\mathcal C_j\}}\bigr],
 \qquad
 H=\int_0^T m(s)m(s)^{\mathsf T}\,ds.
\]
Here $Z_{ij}=p_ip_j$, and $C^\pm$ denotes the true weighted
survival at $T$. Let $D^{\rm hi,\pm}$ be a linear upper bound
on the corresponding weighted absolute terminal displacement.
Theorem~\ref{geom:sampled-range} gives
\begin{align}
 C^-&\ge(1-T/2)Z-D^{\rm hi,-}/2+H/2+B^- ,
       \label{geom:backtracking-survival}\\
 C^+&\ge(1-T/2)Z-D^{\rm hi,+}/2-H/2+B^+ .\notag
\end{align}
The true matrices satisfy
\[
 0\le B^\pm\le TZ,\qquad B^\pm\ge\beta^\pm\circ Z,
\]
where $\circ$ is entrywise multiplication. To see the upper bound,
use $B_\pi\le(V_\pi-|r(T)|)/2\le T$ for relative paths of
speed at most two. The survival inequalities follow by bounding
the two weighted relative variations by $TZ-H$ and $TZ+H$,
exactly as in Theorem~\ref{low:single-survival}.

The interval-distance identity also supplies moment constraints
within a coarse endpoint class. For either
$\varepsilon\in\{-1,1\}$,
\begin{equation}\label{geom:mean-backtracking}
 B_\pi\ge\frac12\bigl[
 \varepsilon(a+c-b)-|a-c|-|b|\bigr].
\end{equation}
Take the weighted expectation in each class pair. The signed
term is a linear combination of the endpoint first-moment blocks
$R_1,R_2,R_3$. Separate convexity bounds the absolute terms by
bilinear rectangle interpolants. For $|b|$, these interpolants
use the second endpoints. For $|a-c|$, they use the individual
increments from $t_1$ to $t_3$, whose moment blocks are
\[
 R_1-R_3,\qquad
 Y_{11}+Y_{33}-Y_{13}-Y_{31}.
\]
The individual increment $f(t_1)-f(t_3)$ in class $i$ lies in
\[
 [\ell_{1,i}-u_{3,i},u_{1,i}-\ell_{3,i}]
 \cap[-(t_3-t_1),t_3-t_1].
\]
Both signed choices in \eqref{geom:mean-backtracking} therefore
give linear lower bounds on $B^\pm$. In contrast with the interval-only
bound \eqref{geom:box-backtracking}, they can use a class's
endpoint means even when its interval box meets the region
$B_\pi=0$.

These inequalities retain information about the order of previously
visited relative positions.

\subsection{Joint bounds at three reference times}
\label{sec:joint-endpoint}

The quantity $v$ depends only on the deficit distribution at time $1/2$.
To couple it to survival at both $7/4$ and $15/8$, reflect each path so
that its position at time $1/2$ is nonnegative, and retain the two later
endpoints with their signs. Write
$(x_1,x_2,x_3)=(f(1/2),f(7/4),f(15/8))$. The reachable domain is
\[
 0\le x_1\le\tfrac12,\qquad |x_2-x_1|\le\tfrac54,
 \qquad |x_3-x_2|\le\tfrac18.
\]
Intersect the two late-endpoint rectangle classifications with this
common domain. The rational boxes supplied with the certificate form a closed cover
consisting of 76 boxes; the first-containing-box rule assigns each path
to exactly one of the classes $\mathcal C_i$, including boundary atoms.
For coverage verification, subdivide each coordinate axis into its box
boundary points and the intervening open intervals. On each Cartesian
product of three of these sets, membership in any given box is constant.
The verifier checks that every such product intersecting the reachable
domain lies in at least one box, treating open endpoints explicitly.

Apply Section~\ref{low:moment-framework} with $K=3$,
$t_1=1/2$, $t_2=7/4$, $t_3=15/8$, including all ten endpoint and
later-increment slacks and their products.

Use the matrices $C_2^\pm$ and $C_3^\pm$ defined as in
Section~\ref{low:two-endpoints}, using the same classes at both times.
They obey \eqref{low:joint-survival} and the following inequalities
expressing the loss of surviving offsets between the two times:
\[
 0\le C_2^\pm-C_3^\pm
 \le (t_3-t_2)Z\pm H_3.
\]
Indeed the lost surviving measure is bounded by the variation of the
relative path on the third segment, whose weighted expectations are
bounded by $(t_3-t_2)Z\pm H_3$. At time $t_3$ strengthen the
range constraints by \eqref{geom:backtracking-survival}, with the
box and mean backtracking bounds \eqref{geom:box-backtracking} and
\eqref{geom:mean-backtracking}. These enforce both the order of sampled
relative positions and their endpoint moments.
The variables $\Pi,E,\mathcal U$ defined in Section~\ref{low:two-endpoints} obey the tangent and tail constraints
of Appendix~\ref{app:technical-moments}, with
$\mathcal U=v$ on moments of actual strategies. The individual inequalities from Corollary~\ref{low:conditional} can
also be imposed on the same survival matrices: since $v\ge u$, every
valid inequality for $u$ remains valid for $v$ with the same right side.

Let
\begin{equation}\label{eq:weights}
 \omega_2=\frac{109374343039}{999951891557},\qquad
 \omega_3=\frac{249998980869}{1999903783114}.
\end{equation}
\begin{theorem}[Joint bound on $v$ and survival at two later times]\label{thm:joint}
Every admissible common independent path law satisfies
\begin{equation}\label{eq:vjoint}
 \begin{aligned}
 v+\omega_2 S(7/4)+\omega_3 S(15/8)&\ge d_v,\\
 d_v&=\frac{117694431732503704061990669164291329371}
 {12799384211929600000000000000000000000000}\\
 &=\JointDecimal\ldots.
 \end{aligned}
\end{equation}
In particular,
\begin{equation}\label{eq:vjoint-clean}
 \int_0^1S(t)\,dt+\frac7{64}S(7/4)+\frac18S(15/8)
 \ge \frac{57169491}{100000000}.
\end{equation}
\end{theorem}

\begin{proof}
The moments of actual strategies satisfy the shared constraints above and have
objective $\mathcal U+\omega_2\sum_{ij}(C^-_{2,ij}+C^+_{2,ij})/2+
 \omega_3\sum_{ij}(C^-_{3,ij}+C^+_{3,ij})/2$ equal to the left side of
\eqref{eq:vjoint}. The supplied rational Lagrangian uses nonnegative
scalar multipliers and positive semidefinite multipliers given as
rational Gram products. Subtracting their paired constraint slacks
bounds the objective from below. To bound the remaining coefficient
residual for actual strategies, divide the contribution of each class pair
with $Z_{ij}>0$ by $Z_{ij}$ (pairs of zero mass contribute zero).
Every product block entry becomes a product of conditional endpoint
means in the specified intervals. The resulting expression is
multiaffine in the three means of each copy, when the two copies are
allowed to vary independently (an enlargement on diagonal pairs).
It is minimized at the rectangle corners. The bounds
$|H_k|\le(t_k-t_{k-1})Z$, $0\le C_k^\pm\le Z$,
$0\le B^\pm\le t_3 Z$, $0\le\Pi\le h^2Z/8$, $0\le E\le h^2/4$
and $0\le \mathcal U\le3/32$ bound the remaining residuals. Taking the least
class-pair bound and using $\sum Z_{ij}=1$ gives an explicit rational
lower bound on the Lagrangian. The complete multiplier arrays, exact
cover, and residual calculation in the ancillary joint certificate
produce $d_v$ in \eqref{eq:vjoint}. Section~\ref{sec:verification}
specifies the verification, including the individual two-time inputs.

For the simple consequence, multiply \eqref{eq:vjoint} by
$\kappa=999951891557/999995923476$. Then $0<\kappa\le1$,
$\kappa\omega_2\le7/64$, $\kappa\omega_3=1/8$, and direct rational comparison gives
$\kappa d_v>919491/100000000$. Nonnegativity of $v,S$ gives
$v+(7/64)S(7/4)+(1/8)S(15/8)\ge919491/100000000$.
Apply Theorem~\ref{thm:early} to obtain \eqref{eq:vjoint-clean}.
\end{proof}

\subsubsection{Nonnegative terms depending on the deficit distribution}
\label{sec:retained}

The rational moment certificates also yield inequalities that retain
nonnegative terms of their Lagrangians. In particular, their contributions
can be combined with inequalities involving the same deficit quantile,
rather than minimizing each contribution separately.
Write $Q_D$ for the quantile in Theorem~\ref{thm:variance} and
$X=Q_D(A),Y=Q_D(B),Z'=Q_D(C)$ for its three values on the uniform simplex.
Then
\[
 P=\E X^2/8,\quad e=\E X/2,\quad v=\E X^2/4+\E XY/8,
 \qquad v-\tfrac32P-\tfrac34e^2=\Var(X+Y+Z')/48.
\]
On the triangle $0\le x\le y\le h$, the convex function
$h x^2/(h-y+x)$, with value zero at $(0,h)$, is at most $xy$.
Indeed the denominator is nonnegative, and
$xy(h-y+x)-hx^2=x(y-x)(h-y)\ge0$.
The function is a perspective of a square; every point of the triangle
lies on a segment between $(0,h)$ and the diagonal, on which its value
is the corresponding affine interpolation of the endpoint product values.
It is therefore the convex envelope of $xy$ on that triangle. Set
\begin{equation}\label{eq:quantile-product}
 J_0(Q_D)=\frac12\int_{\substack{0\le s\le r\\s+r\le1}}
 \frac{hQ_D(s)^2}{h-Q_D(r)+Q_D(s)}\,ds\,dr.
\end{equation}
By the uniform-simplex density and symmetry, $0\le J_0\le v-2P$.

For the rational multipliers of the joint certificate define
\begin{gather*}
 \mu=885624319050/10^{12},\quad \nu=43848192927/10^{12},\\
 \zeta=70524320817/10^{12},\quad \lambda_0=1/50,\quad c_0=3/4,\\
 G(Q_D)=\mu\left[\frac{\Var(X+Y+Z')}{48}
          +c_0(e-\lambda_0/c_0)^2\right]+\nu J_0(Q_D).
\end{gather*}
The coefficient $\mu$ multiplies a weighted-tail constraint with
$A=3/2,B=c_0,\lambda=\lambda_0$ in
\eqref{low:strong-tail-integral}. Its slack on actual strategies is at
least the displayed variance and square, since the additional
Cauchy--Schwarz terms are lower bounds on the weighted tail integral.
The coefficient $\nu$ multiplies $v\ge2P$, and hence contributes at least
$\nu J_0$. The coefficient $\zeta$ multiplies the individual inequality
with weight $\omega_p=3/10$ and bound
$d_p=107867268571759/12800000000000000$ at $15/8$, imposed with
$\mathcal U=v$ (the inequality for $u$ remains valid for $v$).

\begin{theorem}[Joint inequalities retaining deficit information]\label{thm:retained}
Every admissible law satisfies
\begin{align}
 (1-\zeta)v-G(Q_D)+\omega_2 S(7/4)
       +(\omega_3-\zeta\omega_p)S(15/8)
 &\ge d_v+\gamma-\zeta d_p,\label{eq:joint-retained}\\
 v-rG(Q_D)-s_0e+\tfrac3{10}S(15/8)&\ge \widehat d+\widehat b,\label{eq:point-retained}
\end{align}
where $\gamma$ is the exact positive rational number in
\texttt{anc/final/joint\_reference.json}, approximately
$2.50938637436\times10^{-6}$, and
\begin{gather*}
 \widehat\mu=23222312357/25000000000,\quad \widehat\lambda=9/400,\\
 \widehat d=\frac{1563387657525797260713389}{176000000000000000000000000},
\end{gather*}
\[
 r=\widehat\mu/\mu,\qquad s_0=2\widehat\mu(\lambda_0-\widehat\lambda),
 \qquad \widehat b=\widehat\mu(\widehat\lambda^2-\lambda_0^2)/c_0.
\]
\end{theorem}
\begin{proof}
Keep the three nonnegative terms just identified in the Lagrangian
proof of Theorem~\ref{thm:joint}. For each class pair $i,j$, let $r_{ij}$ be its rational lower bound
after normalizing the contribution by $Z_{ij}$, as in the proof of
Theorem~\ref{thm:joint}. Put $r_*=\min_{ij}r_{ij}$. The resulting nonnegative
contribution is $\sum_{ij}p_ip_j(r_{ij}-r_*)$. Retain this contribution,
the multiplier of $W\succeq0$, and the multipliers of selected
nonnegative endpoint and reachability slacks, products of their slacks,
and the four families of entrywise velocity inequalities. These
multipliers are distinct from $\mu,\nu,\zeta$.

The following finite convex minimization bounds these remaining terms.
Each conditional endpoint mean lies in the intersection of its box
with the reachability inequalities. After scaling by eight, these
are integer difference-constraint polytopes. Their vertices are
integral: a connected component of tight difference equalities must
contain a coordinate fixed by a bound, since otherwise all coordinates
in that component could be translated in both directions. Thus the
conditional means are convex combinations of the feasible lattice
points, of which there are 932 over the 76 classes. Represent the
class masses and weighted means by nonnegative masses $x$ on these
points, summing to one.

The normalized endpoint slack contributions are bilinear functions
of the two conditional means, so their minima can be evaluated on
pairs of these lattice points. Adding the residual excess yields an
entrywise nonnegative coefficient matrix in $p_ip_j$. For any such
symmetric matrix $M$, a decomposition
$M\ge\sum_I c_I\mathbf1_I\mathbf1_I^{\mathsf T}$ entrywise, $c_I\ge0$,
gives the lower bound $\sum_I c_I(\sum_{i\in I}p_i)^2$.
The multiplier of $W\succeq0$ gives a squared norm of a rational
linear function of $x$. For the velocity terms use the nonnegative
vector $b(t)=(p+m(t),p-m(t))$ on each segment. Their coefficient
matrix is entrywise nonnegative by the sign of the multipliers.
Extracting blocks of the same form from this matrix and applying
Cauchy--Schwarz on a segment of length $\delta_k$ gives
\[
 \int b(t)^{\mathsf T}M b(t)\,dt
 \ge\sum_I\frac{c_I}{\delta_k}
             \left(\int\mathbf1_I^{\mathsf T}b(t)\,dt\right)^2.
\]
The integrals are linear in the class masses and endpoint increments.
The extracted 133 velocity blocks, endpoint blocks, and Gram square
therefore give a convex quadratic function $F(x)$ of the lattice
masses. For a rational reference point $x_0$ on their simplex,
\[
 F(x)\ge F(x_0)+\min_i\partial_iF(x_0)-
                    \nabla F(x_0)^{\mathsf T}x_0.
\]
The exact evaluation in \texttt{anc/final/recover.py} gives $\gamma$.
Combining these distinct nonnegative contributions with the three
retained slacks gives \eqref{eq:joint-retained}.

For \eqref{eq:point-retained}, use the 30-class certificate at $15/8$
with weight $3/10$ and value $\widehat d$, supplied in
\texttt{circle\_resolve/early\_cost/v\_t1875\_w030\_full.json} in the
ancillary directory. Its weighted-tail multiplier
$\widehat\mu$ uses $A=3/2,B=c_0,\lambda=\widehat\lambda$;
its multiplier of $v\ge2P$ is $71107428127/10^{12}\ge r\nu$.
The same variance identity and completion of the square give the
retained correction $rG+s_0e+\widehat b$. Substitution proves the inequality.
All other multipliers have nonnegative slack contributions. The
cover and rational coefficient checks are specified in
Section~\ref{sec:verification}.
\end{proof}

\section{Movement histories and the final lower bound}\label{sec:history-encoding}
\label{sec:encoding}

Let $F$ be the physical displacement path, with the independent fair
orientation sign included in its law. Its law is reflection-symmetric.
All encodings below are for analysis and use only the speed bound; they
are not restrictions on a player's motion.

\subsection{Moving semicircles}

Let $t_k=k/4$. Independently of $F$, take $U_0$ uniform on $[0,1/2)$
and set
\begin{equation}\label{eq:encoding}
 w_k=\tfrac12\lfloor2(F(t_k)+U_0+t_k)\rfloor-t_k.
\end{equation}
The speed bound implies $w_0=0$ and $w_k-w_{k-1}\in\{-1/4,1/4\}$.
Interpolate the $w_k$ linearly. The moving semicircle with real lift
$[w(t),w(t)+1/2]$ contains $F(t)+U_0$ throughout each step: at its
endpoints this follows from the floor formula, and between them from
its velocity $\pm1$ and the speed bound on $F$. Endpoint containment
is strict for almost every $U_0$, and hence so is containment between
endpoints. The sign sequence is an encoded movement history.

At $t=t_k+s$, $0\le s\le1/4$, extend the history by either sign for
length $s$. After translating the current interval to $[0,1/2]$, their terminal
intervals are $[-s,1/2-s]$ and $[s,1/2+s]$. They cover every reachable
terminal position and overlap. Containment at both endpoints implies
containment throughout the step, since each interval moves at speed
one and the path has speed at most one. A sign is forced only if the terminal
position modulo $1/2$ is within distance $s$ of a boundary. Conditional
on $F$, that position modulo $1/2$ is uniform. The total probability
of forced choices is therefore at most $4s$. Within each prefix, assign
all phases admitting both signs to the sign having the larger forced
mass. Write $p_w$ for the prefix probability and $z_w$ for the
nonnegative difference of its two continuation probabilities. Then
\begin{equation}\label{eq:split}
 0\le z_w\le p_w,\quad \sum_w p_w=1,\quad \sum_w z_w\ge1-4s.
\end{equation}

\begin{lemma}[Survival and identical encodings]\label{lem:collision}
For the encoding through $t_k+s$,
\begin{equation}\label{eq:collision}
 S(t_k+s)\ge\tfrac12\sum_w(p_w^2+z_w^2).
\end{equation}
\end{lemma}
\begin{proof}
Fix two physical paths $F,G$. For each complete label, let $A,B$ be
the phase sets giving that label for $F,G$, of lengths $a,b$.
Starting in opposite semicircles with these phases ensures survival,
because equal labels keep the players in disjoint moving semicircles.
If both sets have positive measure, all differences of phases translated
by $1/2$ belong to the surviving offsets. Up to null endpoints these
are contained in a single interval in $(0,1)$: the relative range is
an interval containing zero, and its complement modulo one is an arc.
The span of the phase differences is at least $a+b$ (use essential
suprema and infima). Hence the conditional survival probability $S_{F,G}$
is at least $a+b$. In particular $4ab\le S_{F,G}(a+b)$, also when one
mass is zero. Summing over labels, whose phase measures for each path
sum to $1/2$, gives $4\sum ab\le S_{F,G}$. Independence and averaging
now give the squared sum of complete-label probabilities as a lower
bound on survival. The two masses for prefix $w$ are
$(p_w+z_w)/2,(p_w-z_w)/2$, giving \eqref{eq:collision}.
\end{proof}

By Cauchy--Schwarz in \eqref{eq:collision}, one obtains the unconditional
bound
\begin{equation}\label{eq:history-base}
 b_0(t_k+s)=2^{-k}(1-4s+8s^2)\le S(t_k+s).
\end{equation}
The next inequalities retain the effect of the early motion on this
concentration.

\subsection{Orthogonal statistics of the encoded histories}

Write $\rho(x)=\dist(x,2\mathbb Z)\in[0,1]$ and define
\[
 \phi_j(x)=\begin{cases}\rho(x),&j\text{ even},\\
 \min\{3/4,\max\{1/4,\rho(x)\}\},&j\text{ odd}.
 \end{cases}
 \qquad m_j=\E\phi_j(F(t_j)).
\]
Because \eqref{eq:encoding} is unbiased rounding to consecutive points
of the lattice $\frac12\mathbb Z-t_j$, and $\phi_j$ is affine between
such points, $\E\phi_j(w_j)=m_j$. In particular $m_2=1/2-d$ for
$d=\E D$. Let the reference distribution be the uniform law of $k$ independent
fair signs, distinct from the actual distribution $p_w$. Put
$X_j=\phi_j(w_j)$, the folded encoded displacement. Define
\[
 I_2=X_2-\tfrac14,\qquad
 I_j=\begin{cases}
 X_j-\tfrac14-\tfrac12X_{j-1},& j\ge3\text{ odd},\\
 X_j-X_{j-1},&j\ge4\text{ even}.
 \end{cases}
\]
These functions have zero conditional means given the previous signs.
At even indices the reference folded positions belong to $\{0,1/2,1\}$,
and the conditional mean of the next folded position is $1/4+X_j/2$.
At odd indices the positions belong to $\{1/4,3/4\}$ and the next
conditional mean is $X_j$. The reference variances are $1/16$ at
positive even indices and $1/32$ at odd indices starting at three:
for the latter, the two successors differ only at the middle preceding
state, of probability $1/2$. Thus the $I_j$ are orthogonal.

For $k\ge2$ define $D_k$ by
\begin{equation}\label{eq:orthogonal-D}
 D_k=32\!\sum_{\substack{3\le j\le\min(k,6)\\j\ {\rm odd}}}
   (m_j-1/4-m_{j-1}/2)^2
  +16\!\sum_{\substack{4\le j\le\min(k,6)\\j\ {\rm even}}}
   (m_j-m_{j-1})^2.
\end{equation}
Bessel's inequality for the centered density $2^kp_w-1$ gives
\begin{equation}\label{eq:bessel}
 2^k\sum_w p_w^2\ge 1+16(m_2-1/4)^2+D_k.
\end{equation}
The uniform word law in this argument is a reference measure, not the
actual strategy.

\begin{theorem}[Deficit and movement-history bound]\label{thm:history}
Put $a_0=|1/2-2d|$. For $k\ge2$ and $0\le s\le1/4$,
\begin{align}
 S(t_k+s)&\ge B_d(t_k+s)+2^{-k-1}D_k,\label{eq:history}\\
 B_d(t_k+s)&=b_0(t_k+s)+2^{1-k}\left[a_0^2+(a_0-2s)_+^2\right].\notag
\end{align}
Consequently,
\begin{equation}\label{eq:history-tail}
 \int_{5/2}^\infty S(t)\,dt\ge
 \frac1{3072}+\frac{a_0^2}{1024}+\frac{a_0^3}{1536}+\frac{D_6}{4096}.
\end{equation}
\end{theorem}
\begin{proof}
Group the first two signs by whether $w_2=0$. By unbiased rounding
of $|F(t_2)|\in[0,1/2]$, the two group probabilities are $2d$ and
$1-2d$. Each group contains $2^{k-1}$ words of length $k$. For
$r=1-4s$, reduce the total of the $z_w$ to $r$ if necessary; the
constraints \eqref{eq:split} continue to hold. Equalizing the two group
masses as far as their upper bounds permit, and using Cauchy--Schwarz
within each group, gives
\[
 \sum_w z_w^2\ge 2^{-k}\{r^2+(r-2\min(2d,1-2d))_+^2\}.
\]
Combine this with \eqref{eq:bessel} and \eqref{eq:collision}. For the
tail, $D_k=D_6$ when $k\ge10$, and direct integration on each quarter
followed by summing the geometric series gives \eqref{eq:history-tail}.
\end{proof}

\subsection{Joint optimization of history and continuation probabilities}
\label{sec:concentration}

The domination $z_w\le p_w$ permits a joint convex bound beyond
separate estimates of the two squared sums. Fix a history length
$l\in\{2,\ldots,6\}$ and use the features
$\Phi=(1,4I_2,\ldots,4I_l)$ on the uniform reference law. Their
actual expectations $M=\E_p\Phi$ are affine in $d,m_3,\ldots,m_l$.
If $k>l$, aggregate the masses in \eqref{eq:split} by their first
$l$ signs; Cauchy--Schwarz supplies the factor $2^{l-k}$ for the
squared sums. For each aggregated prefix, put $\alpha_w=2^lp_w$,
$\beta_w=2^lz_w$, reducing the total of $z$ to $r=1-4s$.
Writing $\E_0$ for uniform reference expectation, the constraints are
$\E_0(\alpha_w\Phi)=M$, $\E_0\beta_w=r$, and $\alpha_w\ge\beta_w\ge0$.

\begin{theorem}[Concentration from prescribed history statistics]\label{thm:cone}
For feasible $M,r$, the minimum of $\E_0(\alpha_w^2+\beta_w^2)$ subject to these
constraints equals
\begin{equation}\label{eq:cone-dual}
 C(M,r)=\sup_{a,B}\{2a^{\mathsf T}M+2Br-\E_0 h(a^{\mathsf T}\Phi,B)\},
\end{equation}
where
\[
 h(A,B)=\begin{cases}(A_+)^2+(B_+)^2,&A\ge B,\\
                    (A+B)_+^2/2,&A<B.
       \end{cases}
\]
Moreover, for every $a,B$, let $(U_w,V_w)$ be the Euclidean projection
of $(a^{\mathsf T}\Phi(w),B)$ onto $\{(a,b):a\ge b\ge0\}$.
Then
\begin{equation}\label{eq:cone-remainder}
 \begin{split}
 S(t_k+s)\ge2^{-k-1}\big[&2a^{\mathsf T}M+2Br-\E_0 h(a^{\mathsf T}\Phi,B)\\
 &+(1-\E_0U_w)^2+(r-\E_0V_w)^2\big],\qquad k\ge l.
 \end{split}
\end{equation}
\end{theorem}
\begin{proof}
The function $h(A,B)$ is the maximum of
$2Aa+2Bb-a^2-b^2$ over the indicated cone. The maximizer is
$(A_+,B_+)$ if $A\ge B$, and otherwise has both coordinates equal to
$(A+B)_+/2$. This gives the dual expression; finite-dimensional convex
quadratic programming duality for a nonempty polyhedral feasible set
ensures equality, including boundary values of the constraints.
The projection inequality strengthens the pointwise dual estimate by
$(\alpha_w-U_w)^2+(\beta_w-V_w)^2$. Jensen's inequality bounds its expectation
by the two displayed squared mean differences. The aggregation factor
and \eqref{eq:collision} give \eqref{eq:cone-remainder}.
\end{proof}

For rational $a,B$, all constants in \eqref{eq:cone-remainder} are
rational. Integrate over a time cell of width $\delta=1/128$ inside a
quarter, using fixed $a,B$ on that cell. The linear parameter $r$ has
cell-average equal to its midpoint value and variance $16\delta^2/12$.
Thus the cell average of the square in $r$ includes this exact variance,
in addition to its value at the midpoint. The other square is constant.
For $k\ge10$, use the same 32 sets of parameters on the 32 cells of
successive quarters with $l=6$. The factor $2^{-k-1}$ gives a convergent
geometric sum, of integral weight $1/131072$ per cell position. This
produces an affine inequality for the entire tail with the same four
folded-displacement variables and $d$.

\subsection{The same displacement statistics in geometric inequalities}

For every $t\ge0$, the auxiliary-circle argument in the proof of
Theorem~\ref{thm:early} applies with $H_t$ the CDF of $\rho(F(t))$.
Indeed $\min(1,\osc r)\le \TV(r)/2+\rho(r(t))/2$ for any relative
path starting at zero: use Lemma~\ref{geom:range-lemma} for terminal
absolute displacement at most one, and $\TV(r)\ge |r(t)|$ otherwise,
as in Lemma~\ref{mod:baseline}. The semicircle probability formula
therefore gives \eqref{eq:cdf-energy} with this folded CDF for all $t$.
On $[0,1]$, $\phi_j'$ is symmetric about $1/2$ and the endpoint values
of $\phi_j$ sum to one. Integration by parts gives
\[
 \int_0^1\phi_j'(x)[H_t(x)+H_t(1-x)-1]dx
     =1-2\E\phi_j(F(t)).
\]
Cauchy--Schwarz and the 1-Lipschitz property of $\phi_j$ now imply
\begin{equation}\label{eq:folded-energy}
 S(t)\ge\tfrac34-\tfrac t2+
 \frac{(|m_j-1/2|-|t-t_j|)_+^2}{c_j},\qquad
 c_j=\int_0^1(\phi_j')^2=\begin{cases}1,&j\text{ even},\\1/2,&j\text{ odd}.\end{cases}
\end{equation}
For any real $z$, a supporting affine lower bound for the last term
is $2z(m_j-1/2)-2|z||t-t_j|-c_j z^2$. Its cell integral can be
strengthened by an explicit remainder. For $z\ne0$, set
$X=\operatorname{sgn}(z)(m_j-1/2)-|t-t_j|$ and $a=c_j|z|$.
As time varies uniformly over one cell, $X$ is uniform on an interval
of length $\delta$ (the $t_j$ are cell boundaries). The remainder before
division by $c_j$ is $\E(X_+)^2-2a\E X+a^2$. Its minimum over the
location of the interval is
\begin{equation}\label{eq:folded-remainder}
 \begin{cases}
 \delta^2/12,&a\ge\delta/2,\\
 a\delta+a^2-(4/3)a\sqrt{2\delta a},&0\le a<\delta/2.
 \end{cases}
\end{equation}
For the first case the minimizing interval lies in $[0,\infty)$ and
is centered at $a$. In the second case, differentiating with respect
to its lower endpoint gives upper endpoint $\sqrt{2\delta a}$;
substitution gives the formula, with the case $a=0$ interpreted by
continuity. Rational upper bounds on the square root give rational
lower bounds on the remainder.

Finally, a bound on early aligned motion gives another constraint on
the same survival function. Define
\[
 A_* = \sup_{0<h'\le1/2}\frac{(\E|F(h')|)^2}{4h'}\in[0,1/8].
\]
For $T\ge1/2$, reflect each path so its displacement at $h'$ is
nonnegative, restoring independent fair physical signs afterwards.
For equal signs, the variation bound for independent directed paths is
$T-\int_0^T(\E f'(s))^2ds$, which is at most
$T-(\E|F(h')|)^2/h'$ by Cauchy--Schwarz. The expected auxiliary-circle
distance is at most $1/2$. Retaining only the equal-sign contribution
(probability $1/2$) gives
\begin{equation}\label{eq:aligned-later}
 S(T)\ge\tfrac38-\tfrac T4+A_*.
\end{equation}
At time $h'$, the first-half argument of Theorem~\ref{thm:early}
gives $S(h')\ge1-h'+(h'-\E|F(h')|)^2/(2h')$, using
$\E\min(D_{h'},D'_{h'})\ge (\E D_{h'})^2/h'$. Thus for every
$\eta\ge0$ the identity obtained by completing a square yields
\begin{equation}\label{eq:aligned-early}
 A_*+\tfrac\eta2[S(h')-1+h']\ge\frac{h'\eta}{4(1+\eta)}.
\end{equation}
These inequalities link early efficient motion to later survival.

\subsection{A certificate for one survival function}
\label{low:assembly}

All the preceding inequalities apply to the same admissible strategy.
We now integrate them using a finite collection of actual averages of
its survival function and its deficit distribution. The resulting
linear inequalities yield a rational certificate for the full expected
meeting time.

\subsubsection{Time averages and deficit averages}

Put $\delta=1/128$, $N=320$, and define
\[
 s_j=\frac1\delta\int_{j\delta}^{(j+1)\delta}S(t)\,dt
       \quad(0\le j<N),\qquad
 \xi=\int_{5/2}^\infty S(t)\,dt-1/3072.
\]
Then $\E\tau=\delta\sum_j s_j+\xi+1/3072$.
Equation~\eqref{eq:history-base} ensures $\xi\ge0$. We may assume
$\E\tau\le1$, since larger expected times satisfy the desired bound.
In particular $\xi\le1$. Monotonicity and the Lipschitz bound in
Section~\ref{sec:model} give
\[
 0\le s_{j+1}\le s_j\le1,\qquad s_j-s_{j+1}\le\delta.
\]
Writing $\bar g_j,\bar b_{0,j}$ for the averages of the functions in
\eqref{low:point-envelope} and \eqref{eq:history-base}, we have
$s_j\ge\max(\bar g_j,\bar b_{0,j})$. Both averages are evaluated
exactly by integrating affine or quadratic pieces.

The first-unit inequality is
\begin{equation}\label{eq:integrated-first-unit}
 \delta\sum_{j=0}^{127}s_j\ge9/16+v.
\end{equation}
For $T=k\delta$ in either retained inequality
\eqref{eq:joint-retained}--\eqref{eq:point-retained}, replace $S(T)$
by either of its upper bounds $s_{k-1}$ and $s_k+\delta/2$.
The survival coefficients in these inequalities are nonnegative,
so both choices give valid inequalities on the averages.

Divide $[0,h]$, $h=1/2$, into 64 intervals of length $\delta$.
For $i=0,\ldots,63$ let $a_i=i\delta$ and set
\begin{equation}\label{eq:deficit-averages}
 q_i=\frac1\delta\int_{a_i}^{a_i+\delta}q(s)\,ds,\quad
 b_i=\frac1\delta\int_{a_i}^{a_i+\delta}q(s)^2\,ds,\quad
 l_i=\frac1\delta\int_{a_i}^{a_i+\delta}\frac{s-a_i}{\delta}q(s)^2\,ds.
\end{equation}
These definitions give the exact identities
\begin{equation}\label{eq:deficit-mean-identities}
 d=\delta\sum_iq_i,\qquad e=\frac\delta2\sum_ib_i,\qquad
 P=\frac{\delta^2}4\sum_i(ib_i+l_i).
\end{equation}
Since $q$ is nonincreasing in $[0,1]$, both $q_i$ and $b_i$ are
nonincreasing, $b_i\le q_i$, and $b_i\ge q_i^2$ by Jensen's
inequality. Moreover $l_i\le b_i/2$ by the reverse Chebyshev
integral inequality (the weight is increasing and $q^2$ decreasing),
and $l_i\ge b_{i+1}/2$ for $i<63$ because $q(s)^2$ on interval $i$
is at least its average on interval $i+1$. For rational $z$,
$b_i\ge2zq_i-z^2$ gives an affine lower constraint.
Jensen's inequality on each pair of deficit intervals also gives
\begin{equation}\label{eq:central-jensen}
 v-2P\ge\frac{\delta^2}{8}\sum_{i,j}(q_i+q_j-1)_+^2.
\end{equation}
The right side admits rational affine lower bounds from the
supporting inequality $(x_+)^2\ge2zx-z^2$ for $z\ge0$.

The proof of Theorem~\ref{thm:early} gives, for $t\le h$,
\[
 S(t)\ge1-t+\frac12\int_{1-2t}^h q(s)^2\,ds,
\]
where the integral is zero for $1-2t\ge h$. For $h\le t\le3/4$,
\eqref{eq:energy-profile} gives
$S(t)\ge3/4-t/2+(1/2)\int_{2t-1}^h q(s)^2\,ds$.
In each time cell the moving lower limit sweeps a rational interval
$[k_0,k_1]$ of length $2\delta$. Its averaged contribution is the
integral of $q(s)^2$ with weight
$\tfrac12\min\{1,\max\{0,(s-k_0)/(k_1-k_0)\}\}$.
The weight is affine on each deficit interval, and
\eqref{eq:deficit-averages} gives its integral exactly. The complete
second-half inequality is
\begin{equation}\label{eq:second-half-integral}
 \delta\sum_{j=64}^{127}s_j\ge3/16+v-P.
\end{equation}
It follows by integrating \eqref{eq:energy-profile}, whose exterior
and central contributions sum to $v-P$.

\subsubsection{Continuum supporting inequalities for the deficit quantile}

The same deficit distribution determines $v$, $G(Q_D)$, $v-u$, and $e$.
For fixed $\theta,\chi\ge0$ and $\nu_1\in\mathbb R$, the functional
\[
 H(Q)=v(Q)+\theta G(Q)+\chi(v-u)(Q)+\nu_1 e(Q)
\]
is convex on nondecreasing quantiles $Q:[0,1]\to[0,h]$.
Indeed $v$ is the sum of $\E X^2/8$ and $\E(X+Y)^2/16$,
$G$ is a nonnegative combination of variances, squares, and the
convex perspective integral \eqref{eq:quantile-product}, $v-u$ is a
variance, and $e$ is linear. For a rational nondecreasing piecewise
constant reference quantile $Q_0$, take an affine lower bound
\[
 H(Q)\ge H_0+\int_0^1 g_0(s)[Q(s)-Q_0(s)]\,ds.
\]
The quadratic terms use their exact tangents at $Q_0$. For the
perspective term use a supporting affine function on each rectangle
of reference ranks in the triangular integration domain; at the
zero-denominator point the zero function suffices. The rational
coefficients of each affine support may be rounded down, including
its constant term, since $Q\ge0$. In that case $H_0$ is the value of
this affine lower bound at $Q_0$, rather than $H(Q_0)$.
For equal rank intervals with an even number of intervals, integration
on the triangle gives a piecewise affine $g_0$ with rational
coefficients.

For every rational $\lambda$, layer cake for an increasing function
$Q\in[0,h]$ gives
\[
 \int_0^1(g_0(s)-\lambda)Q(s)\,ds
 \ge h\min_{0\le r\le1}\int_r^1(g_0(s)-\lambda)\,ds.
\]
Indeed each superlevel set of $Q$ is an upper interval. Since
$\int Q=d$, this yields the affine inequality
\begin{equation}\label{eq:quantile-affine}
 H(Q)\ge \lambda d+H_0-\int_0^1g_0(s)Q_0(s)\,ds
              +h\min_{0\le r\le1}\int_r^1(g_0(s)-\lambda)\,ds.
\end{equation}
The last minimum is over piecewise quadratics and is computed by
checking their endpoints and stationary points. Thus the reference
quantiles and tangent parameters give exact rational constraints valid
for every deficit law, not merely laws on a finite set of deficits.

\subsubsection{The rational certificate}

The unknowns in the final linear inequalities are the 320 averages
$s_j$, the seven scalars $d,\xi,v,G(Q_D),v-u,e,A_*$, the 192 deficit
averages in \eqref{eq:deficit-averages}, and the four folded displacement
means $m_3,\ldots,m_6$. These 523 quantities lie in $[0,1]$ for an
actual strategy with $\E\tau\le1$ by their definitions and the bounds
above. In particular $G\ge0$ and $G\le1$ follow from $0\le Q_D\le h$,
$0\le e\le h/2$ and its displayed coefficients in
Section~\ref{sec:retained}. We regard the quantities as separate
variables of a relaxation, imposing the valid affine constraints
rather than their full distributional identities.

In addition to the inequalities just derived, include the following:
\begin{itemize}
\item The cell averages of \eqref{eq:aligned-later} and
      \eqref{eq:aligned-early}, with rational $\eta$, integrate exactly
      since their time terms are affine.
\item The cell averages of \eqref{eq:history}, and the tail bound
      \eqref{eq:history-tail}. The right sides are convex in the
      displacement means; supporting affine inequalities at rational
      reference means are used, integrating the powers of positive
      parts exactly.
\item The affine cell and tail inequalities from
      \eqref{eq:cone-remainder}, including their exact integrated
      squared remainders. Use $l=\min(k,6)$ on quarter $k\ge2$.
\item The affine cell inequalities from \eqref{eq:folded-energy},
      strengthened by the rational lower bounds in
      \eqref{eq:folded-remainder}.
\end{itemize}

Let $x\in[0,1]^{523}$ denote the vector of these quantities and write
all the selected inequalities as $a_i^{\mathsf T}x\ge b_i$.
Let $c$ be the coefficient vector for $\delta\sum_j s_j+\xi$.
For nonnegative rational multipliers $\lambda_i$, weak duality on
the box gives
\begin{equation}\label{eq:final-affine-cert}
 \E\tau\ge \frac1{3072}+\sum_i\lambda_i b_i+
 \sum_{j=1}^{523}\min\left\{0,c_j-\sum_i\lambda_i a_{ij}\right\}.
\end{equation}
This inequality bounds every remaining coefficient explicitly, without
requiring exact stationarity of a numerical optimizer.

\begin{table}[ht]
\centering\small
\caption{Active inequalities in \texttt{profile\_certificate.json},
identified by the row types reconstructed in \texttt{verify\_profile.py}.}
\label{tab:lower-active}
\begin{tabular}{@{}p{.36\linewidth}p{.53\linewidth}r@{}}\toprule
Mathematical source & Row types & Count\\\midrule
\eqref{low:point-envelope}, \eqref{eq:history-base}; shape of $S$
 & \texttt{baseline}, \texttt{mono}, \texttt{lip} & 166\\
\eqref{eq:joint-retained}, \eqref{eq:point-retained}
 & \texttt{joint}, \texttt{point} & 4\\
\eqref{eq:integrated-first-unit} & \texttt{early\_integral} & 1\\
\eqref{eq:quantile-affine} & \texttt{quantile} & 2\\
\eqref{eq:deficit-averages}--\eqref{eq:central-jensen}
 & \texttt{mean\_d}, \texttt{mean\_e}, \texttt{cdf\_le},
   \texttt{cdf\_weight}, \texttt{q\_mon}, \texttt{b\_mon},
   \texttt{l\_mon}, \texttt{square}, \texttt{central} & 162\\
Early/exterior survival; \eqref{eq:second-half-integral}
 & \texttt{early\_exterior}, \texttt{second\_half} & 54\\
\eqref{eq:aligned-later}, \eqref{eq:aligned-early}
 & \texttt{late\_velocity}, \texttt{time} & 24\\
\eqref{eq:history}, \eqref{eq:history-tail} & \texttt{p} & 44\\
\eqref{eq:cone-remainder} (cell and tail) & \texttt{cone}, \texttt{cone\_tail} & 38\\
\eqref{eq:folded-energy}, \eqref{eq:folded-remainder} & \texttt{e} & 22\\\midrule
Total && 517\\\bottomrule
\end{tabular}
\end{table}

\begin{theorem}[Unrestricted lower certificate]\label{low:main}
For every common independent path law of speed at most one on the
unit circle,
\[
 \E\tau\ge C_*=\LowerDecimal\ldots.
\]
In particular $R_{\rm sym}(L)\ge C_*L>\LowerDisplay L$.
\end{theorem}
\begin{proof}
The file \texttt{anc/final/profile\_certificate.json} specifies the
517 positive rational multipliers and the rational parameters of their
inequalities (Table~\ref{tab:lower-active}). The verifier
\texttt{verify\_profile.py} in the same directory reconstructs each coefficient
and right side from the formulas above and the moment certificate
data, and evaluates \eqref{eq:final-affine-cert} with exact rational
arithmetic. Its value is the exact rational $C_*$ in the same file,
strictly greater than $\LowerDisplay$. Each inequality is valid for
the actual quantities of an admissible strategy; hence the certificate
applies to all such strategies. Scaling restores $L$.
\end{proof}

\section{Exact verification and conclusions}
\label{sec:verification}

The ancillary directory specifies the complete strategy and rational
certificates for Theorem~\ref{intro:main}. From the source root run
\begin{center}
 \texttt{python3 -B anc/verify\_all.py}.
\end{center}
The verifier uses rational arithmetic and exact bounded integer
operations; no numerical optimization solver is required. The full
verification uses Python~3 with NumPy for the bounded integer
matrix products and a C++17 compiler supporting signed 128-bit
integers for the word-pair calculation. OpenMP parallelizes that
calculation. Assertions must be enabled. SHA-256 checks identify the
ancillary data, and the displayed constants in
\texttt{certified\_values.tex} are generated from the exact values.

For the upper bound, the integer word distribution and complete
renewal counts are in \texttt{anc/final}. The C++ verifier independently
computes every word-pair contribution as in
Appendix~\ref{sup:integer-verification}; rational inversion verifies
the finite expected meeting time. The eight-word counterexample, negative-curvature matrix, and the
finite family of Theorem~\ref{thm:history-obstruction} are checked
separately. The sharp early
three-prefix family is also verified independently.

For the lower bound, the endpoint envelope and individual and joint
moment certificates specify the exact endpoint covers, coefficients,
and rational multipliers. Cover checks include boundary atoms.
Semidefinite multipliers are verified by integer elimination or
rational Gram products, and residual bounds by rational comparison.
The class-pair residuals and retained nonnegative contributions in
Theorem~\ref{thm:retained} are reconstructed from these data, including
the 932 feasible lattice points and the convex quadratic supporting
inequality. The final certificate, in
\texttt{anc/final/profile\_certificate.json}, contains the nonzero
multipliers and the reference parameters for all the affine constraints
in Section~\ref{low:assembly}. Its evaluation is independent of the
numerical procedure used to find these multipliers.

The refutation of COHATO, its restricted optimality, and the approximation
and optimality theory of finite-support renewals are independent of the
large numerical certificates. The exact value remains open. The following
question isolates the remaining attainment issue.

\begin{quote}
\textbf{Conjecture.} Some finite distribution of unit-speed trajectories
of a common finite duration, repeated with independent choices of
trajectory and fair direction, attains $R_{\rm sym}(L)$.
\end{quote}
Theorem~\ref{thm:renewal-approximation} establishes equality of the
infima, not attainment at a finite support size. Theorem~\ref{thm:history-obstruction}
shows that checking only reweightings of supported histories does not
resolve this conjecture.

\appendix
\section{Integer verification of the word distribution}
\label{sup:integer-verification}

For a word pair and physical headings $\alpha,\beta$, multiply its
relative path by $m$. Its step increments are
$(\alpha w_k-\beta z_k)/2\in\{-1,0,1\}$. Record the first traversal of
each interval $(i,i+1)$ modulo $m$. If cell $i$ is first traversed in
step $k$ (numbered from zero), its midpoint first meeting time in units
of $1/(4m)$ is $2k+1$. If the cell is unvisited, the time spent is the
full duration, equal to $2\ell(w)$ in these units for the equal-duration
law, and the terminal cell is obtained by subtracting the integer
terminal relative displacement modulo $m$.

Write $b_w$ for the integer word weight and $D=\sum_w b_w$. Let $A_i$
be the sum of midpoint time numerators over ordered word pairs and the
four heading pairs, weighted by $b_wb_z$; let $M_{ij}$ be the analogous
integer count of failed rounds from cell $i$ to cell $j$. Exchanging
words preserves the multiset of the four relative paths, so distinct
unordered pairs can instead be counted with factor two. Reflection
then gives the reduced data, for $0\le i,j<32$, as
\begin{equation}\label{sup:exact-cost}
 \bar a_i=\frac{A_i}{16mD^2},\qquad
 \bar Q_{ij}=\frac{M_{ij}+M_{i,m-1-j}}{4D^2},\qquad m=64.
\end{equation}
The file \texttt{anc/final/renewal\_counts.txt} contains all 64
numerators $A_i$ and the full $64\times64$ matrix $M$.
The C++17 program \texttt{verify\_renewal.cpp} in the same directory
reconstructs these integers directly from the word table; the Python
verifier checks reflection, the maximum row sum, and solves the reduced
renewal equation over the rationals. All count accumulators fit in
signed 128-bit integers: their magnitudes are bounded by
$8\ell(w)D^2$ for the time numerators and $4D^2$ for transition counts.

The word table specifies the strategy without reference to the search
that found it: draw a uniform integer from $1$ to $D$, select a word by
cumulative weights, independently choose a fair local direction, and
execute its letters. Repeat after every unsuccessful round.

\subsection{Matrices for the eight-word strategy}
\label{sup:small-kernel-details}
For words $i,j$, let $A_{ij}$ be the expected time spent in their
round and $B_{ij}$ its failure probability, averaging over a uniform
offset and the four heading pairs. In the table order, the exact
integer matrices are
\begin{equation}\label{sup:small-kernels}
\begin{split}
32A&=\begin{pmatrix}
28&22&16&16&24&16&16&16\\
22&28&18&18&23&18&20&18\\
16&18&28&24&16&25&24&24\\
16&18&24&30&16&26&27&27\\
24&23&16&16&28&16&16&16\\
16&18&25&26&16&34&26&33\\
16&20&24&27&16&26&30&27\\
16&18&24&27&16&33&27&34
\end{pmatrix},\\[1ex]
4B&=\begin{pmatrix}
2&0&0&0&0&0&0&0\\
0&2&0&0&1&0&0&0\\
0&0&2&0&0&1&0&0\\
0&0&0&2&0&0&1&1\\
0&1&0&0&2&0&0&0\\
0&0&1&0&0&2&0&1\\
0&0&0&1&0&0&2&1\\
0&0&0&1&0&1&1&2
\end{pmatrix}.
\end{split}
\end{equation}
These entries follow directly from the relative ranges. To specify
the calculation, put $x_i(k)=\sum_{j=0}^{k-1}w_{i,j}$ and, for
$k=0,\ldots,6$, let
\[
 r_{ij}^{\pm}(k)=
 \max_{0\le q\le k}(x_i(q)\pm x_j(q))
 -\min_{0\le q\le k}(x_i(q)\pm x_j(q)),
\]
\[
 s_{ij}(k)=4-\frac{
 \min\{4,r_{ij}^-(k)\}+\min\{4,r_{ij}^+(k)\}}2.
\]
The quantity $s_{ij}(k)$ is four times survival at time $k/4$.
Survival is affine on each quarter-step: the relative vertices and
their extrema lie on the half-integer grid, so a range extension
and its saturation occur at step endpoints. Hence
\[
 32A_{ij}=4+2\sum_{k=1}^{5}s_{ij}(k)+s_{ij}(6),
 \qquad 4B_{ij}=s_{ij}(6),
\]
which verifies~\eqref{sup:small-kernels} by integer arithmetic.

\section{Detailed inequalities for deficit moments and survival averages}
\label{app:technical-moments}

\subsection{Inequalities for the basic deficit bound}
\label{low:joint-cost}

Use $h=1/2$, $u=P+e^2$, and $D=h-X$ as in Section~\ref{low:two-endpoints},
where $X=f(h)$ and $X'=g(h)$ after reflection.
The matrix
\[
 M=\frac12(R_1+R_1^{\mathsf T}+\overline D_1^-)
\]
upper-bounds the class-pair weighted expectation of $\max(X,X')$.
Hence
\[
 \underline e=\frac12\left(h\sum_{i,j}Z_{ij}-\sum_{i,j}M_{ij}\right)
 \le e.
\]
The auxiliary matrix $\Pi$ and scalar $E$ defined in Section~\ref{low:two-endpoints}
satisfy
\[
 0\le\Pi\le h^2Z/8,\qquad 0\le E\le h^2/4.
\]
For any fixed rational tangent values $a_{ij}\in[0,h]$ and
$\lambda\ge0$, impose
\begin{align}
 \Pi_{ij}
 &\ge\frac18\bigl[(h^2-a_{ij}^2)Z_{ij}
                          -2(h-a_{ij})M_{ij}\bigr],           \label{low:P-tangent}\\
 E&\ge2\lambda\underline e-\lambda^2.                         \label{low:e-tangent}
\end{align}
The actual choices
\[
 \Pi_{ij}=\frac18\mathbb E[
       (h-\max(X,X'))^2\mathbf1_{\{f\in\mathcal C_i,\ g\in\mathcal C_j\}}],
 \qquad E=e^2
\]
satisfy these inequalities and have $\sum_{i,j}\Pi_{ij}+E=u$.
Indeed, \eqref{low:P-tangent} is the tangent inequality for
$(h-x)^2$; its nonpositive slope permits substitution of the upper
bound $M$. Equation \eqref{low:e-tangent} follows from the square
tangent for $e^2$.

The common deficit distribution gives a stronger family of
inequalities. Let $q(s)=\Pr(D>s)$ for $0\le s\le h$. Then
\begin{equation}\label{low:weighted-tail-identity}
 P+2\lambda e
 =\int_0^h(\lambda+s/4)q(s)^2\,ds.
\end{equation}
Choose a partition of $[0,h]$ such that every endpoint class has
its deficit interval within one partition interval. For an interval
$[a,b]$ of this partition,
\[
 m_{ab}=\int_a^b q(s)\,ds
       =\mathbb E\min((D-a)_+,b-a)
       =w_{ab}^{\mathsf T}z
\]
is linear in the class masses and first endpoint moments.
A class below $a$ contributes zero, a class above $b$ contributes
$(b-a)p_i$, and a class within $[a,b]$ contributes
$(h-a)p_i-y_{1,i}$.

\begin{lemma}[Weighted Cauchy--Schwarz bound]\label{low:weighted-tail}
Fix $\lambda>0$. For each deficit interval $[a,b]$, let
$c_{ab,\lambda}>0$ satisfy
\[
 4c_{ab,\lambda}
 \log\frac{\lambda+b/4}{\lambda+a/4}\le1.
\]
Then every admissible path law satisfies
\begin{equation}\label{low:weighted-tail-cut}
 u\ge\sum_{[a,b]}c_{ab,\lambda}
                   w_{ab}^{\mathsf T}Ww_{ab}-\lambda^2.
\end{equation}
\end{lemma}

\begin{proof}
Weighted Cauchy--Schwarz gives
\[
 \int_a^b(\lambda+s/4)q(s)^2\,ds
 \ge
 \frac{m_{ab}^2}
 {4\log((\lambda+b/4)/(\lambda+a/4))}.
\]
Sum over the partition, use \eqref{low:weighted-tail-identity},
and then use $e^2\ge2\lambda e-\lambda^2$.
Finally $m_{ab}^2=w_{ab}^{\mathsf T}Ww_{ab}$ for a collection of moments of an actual strategy.
\end{proof}

This lemma couples $P$ and $e^2$ through the same tail probability function and applies to arbitrary deficit distributions,
including distributions with atoms.
Its coefficients can be verified rationally. For $x\ge1$, a positive
integer $N$, and $z=(x-1)/(x+1)$,
\begin{equation}\label{low:log-upper}
 \log x\le
 2\sum_{j=0}^{N-1}\frac{z^{2j+1}}{2j+1}
 +\frac{2z^{2N+1}}{(2N+1)(1-z^2)}.
\end{equation}
The series expansion of $2\operatorname{atanh}z$ proves this bound
by replacing every remaining denominator by $2N+1$.
For rational $x$, the right side is rational. The certificate uses
$N=160$ and checks the required coefficient inequality against
\eqref{low:log-upper}.

To impose selected weighted Cauchy--Schwarz inequalities, introduce $\mathcal U$ with
\[
 0\le \mathcal U\le3/32,\qquad \mathcal U\ge\sum_{i,j}\Pi_{ij}+E,
\]
and replace $u$ by $\mathcal U$ in \eqref{low:weighted-tail-cut}.
The collection of moments of an actual strategy $\mathcal U=u$ is feasible because
$P\le h^2/8$ and $e^2\le h^2/4$.

\subsection{Further inequalities for the strengthened deficit bound}
\label{low:strong-tail}
Theorem~\ref{thm:variance} and the definition of $v$ give
\[
 v\ge P+e^2,\qquad v\ge 2P,\qquad
 v\ge\tfrac32P+\tfrac34e^2.
\]
Introduce $\mathcal U=v$ on moments of actual strategies and impose the three corresponding
linear inequalities in $\sum\Pi_{ij}$ and $E$, as well as $0\le \mathcal U\le3/32$.
More generally, if $A,B\ge0$ and $v\ge AP+Be^2$ (for example any
nonnegative convex combination of the displayed inequalities), then for
$B>0$ and $\lambda\ge0$,
\begin{equation}\label{low:strong-tail-integral}
 v\ge\int_0^h(As/4+\lambda)q(s)^2\,ds-\lambda^2/B.
\end{equation}
For $B=0$ take $\lambda=0$ and omit the last term. This follows by
completing the square in $Be^2-2\lambda e$. Weighted Cauchy--Schwarz
on each deficit interval gives
\[
 \int_a^b (As/4+\lambda)q(s)^2\,ds
 \ge c\,m_{ab}^2,
 \quad c\int_a^b\frac{ds}{As/4+\lambda}\le1,
\]
with $c=0$ if the reciprocal integral diverges. The linear tail
integrals $m_{ab}$ were defined in Section~\ref{low:joint-cost};
their squares are linear in $W$ on moments of actual strategies.

A complementary inequality uses an upper bound on the tail probability.
For $0\le q\le M$, $w>0$, and $k\ge0$, completing the square yields
\begin{equation}\label{low:mass-cap}
 wq^2\ge2kMq-\left(\frac{k^2}{w}-\frac{(k-w)_+^2}{w}\right)M^2.
\end{equation}
Indeed, if $k\le w$ the ordinary square inequality suffices. If
$k>w$, the minimum of $(\sqrt{w}q-kM/\sqrt w)^2$ on $[0,M]$
is attained at $q=M$, giving the stated correction. On $[a,b]$,
use $w=As/4+\lambda$ and
$M=\sum_{i:h-\ell_{1,i}>a}p_i$; then $q(s)\le M$ almost everywhere.
Integration gives a lower bound $2kM m_{ab}-c'M^2$ with $c'$ an
upper bound on the integral of the coefficient in parentheses.
This expression is linear in the lifted matrix $W$.
The coefficient is piecewise affine or reciprocal in $w$, and its
integral is bounded by rational arithmetic using
\eqref{low:log-upper}. The exceptional endpoint $w=0$ has measure zero.
The Cauchy--Schwarz inequality and \eqref{low:mass-cap} can be chosen independently
on each deficit interval. Summing them and subtracting the scalar
term in \eqref{low:strong-tail-integral} yields a valid constraint
on $\mathcal U$. This construction also applies with $\mathcal U=u$, $A=B=1$.

\section{Bounding the remaining terms of rational Lagrangians}
\label{low:verification}

We use the rational lower-bound certificates defined in
Section~\ref{low:moments}. Subtracting each nonnegative constraint slack
paired with its multiplier gives a Lagrangian no larger than the quantity
being bounded. It remains to bound its affine expression at the moment
variables of actual strategies.

All coefficients are reconstructed using rational arithmetic.
Positive definite multipliers are checked by fraction-free integer
elimination with positive leading principal minors. Positive semidefinite
multipliers given as rational Gram products are checked by reconstructing
those products; singular Gram products do not require positive pivots. The interval and tangent inequalities, and the
formulas for products of slacks determine the other coefficients.

For a bound on $S(h)$ from a single endpoint classification with $h$ the reference time, the elementary bounds
\[
 0\le R\le hZ,\quad0\le Y\le h^2Z,\quad
 |H|\le hZ,\quad0\le C^\pm\le Z,\quad\sum_{i,j}Z_{ij}=1
\]
bound every residual coefficient.
For bounds using several endpoints, use
\[
 (W_{ab})_{ij}=Z_{ij}x_{a,i}x_{b,j},\qquad
 x_{0,i}=1,\quad x_{k,i}=y_{k,i}/p_i\in I_{k,i}\quad(p_i>0).
\]
For zero mass choose any $x_{k,i}\in I_{k,i}$, as above. The resulting expression for each class pair is affine in each copy of
its vector of conditional means separately. Minimize over pairs of box
vertices, allowing the copies to vary independently even on diagonal
class pairs; this enlarges the domain and therefore preserves a lower
bound. The remaining bounds are
\[
 |(H_k)_{ij}|\le\delta_kZ_{ij},\quad
 0\le C_k^\pm\le Z,\quad0\le\Pi\le h^2Z/8,\quad
 0\le E\le h^2/4,\quad0\le \mathcal U\le3/32.
\]
Summing the resulting bounds for each class pair and then taking
the smallest class-pair value uses $\sum Z_{ij}=1$.
The scalar terms are bounded separately. These rules also verify
the inequalities coupling $u$ or $v$ to later survival in Corollary~\ref{low:conditional}.

\section{A finite family satisfying all supported-history conditions}
\label{app:history-example}

The nine suffix words in order are
\[
\begin{array}{ccccc}
 \texttt{-++-+-}&\texttt{+--++-}&\texttt{------}&\texttt{++++--}&\texttt{----++}\\
 \texttt{++++++}&\texttt{--++++}&\texttt{+-+--+}&\texttt{++----}&
\end{array}
\]
(each letter lasts $1/4$). Prepend $\texttt{++}$ to each, and include
all nine reflections. Every distinct pair of suffix words has difference
range at least one; opposite initial headings meet in the initial
half-tour. The suffix matrix $T$ of truncated means for a shared
orientation, obtained by integrating $1-\min(1,\osc(f_i-f_j))$ on
each quarter-step, is
\[
 8T=\begin{pmatrix}
 12&3&4&4&4&4&7&5&5\\
 3&12&4&4&4&4&6&7&6\\
 4&4&12&2&10&2&6&3&2\\
 4&4&2&12&2&10&2&5&6\\
 4&4&10&2&12&2&6&3&2\\
 4&4&2&10&2&12&2&5&6\\
 7&6&6&2&6&2&12&5&2\\
 5&7&3&5&3&5&5&12&7\\
 5&6&2&6&2&6&2&7&12
 \end{pmatrix}.
\]
With $E=\mathbf1\mathbf1^{\mathsf T}$ of size nine, the full matrix is
$A=\left(\begin{smallmatrix}T+E/2&E/4\\ E/4&T+E/2\end{smallmatrix}\right)$.
The objective \eqref{eq:diagonal-renewal} diverges at the point masses,
so it attains a minimum $J_*$ over the simplex. Equivalently,
$p^{\mathsf T}(A+J_*I)p\ge J_*$ for all distributions, with equality at
a minimizer (also at point masses the inequality is valid). Let
$m=\min_{q\in\Delta_9}q^{\mathsf T}(T+E/2+J_*I)q\ge1/2$,
where $\Delta_9$ is the probability simplex. If the positive-heading
group has mass $\theta$, the quadratic form is at least
$m(\theta^2+(1-\theta)^2)+\theta(1-\theta)/2$. This is minimized at
$\theta=1/2$, and equality is obtained by using the same minimizing $q$
in both groups. Thus a reflection-symmetric minimizer exists, and its
value is the minimum of
\[
 J(q)=\frac{3/8+q^{\mathsf T}Tq/2}{1-q^{\mathsf T}q/2}.
\]
The leading principal minors of $8T$ are
\[
 12,135,1332,13140,47232,169776,909504,5999616,32864256,
\]
so $T+bI$ is positive definite for $b=0.74645$. Cauchy--Schwarz
in this matrix gives
\[
 \min_{q\in\Delta_9}q^{\mathsf T}(T+bI)q
 \ge (\mathbf1^{\mathsf T}(T+bI)^{-1}\mathbf1)^{-1}>2b-3/4.
\]
The last strict comparison follows from the exact difference
\[
 (\mathbf1^{\mathsf T}(T+bI)^{-1}\mathbf1)^{-1}-(2b-3/4)
 =\frac{3413098644225954547091122647}{366928682941216267638609605780000}>0.
\]
The rational vector
$(10807,9712,12557,11777,12557,11777,11116,7815,11882)/10^5$
gives $J(q)=56343350381/75481248984<0.746455$. These strict comparisons,
the positive definiteness and every pairwise range and integral are
checked by \texttt{anc/verify\_history\_example.py} using rational
arithmetic. This completes the construction in
Theorem~\ref{thm:history-obstruction}.

\section{Proof of the restriction on straight paths}
\label{app:straight-exclusion}
\begin{proof}[Proof of Proposition~\ref{prop:straight-exclusion}]
Let $G$ be an independently drawn signed first-round path of the
opponent and suppose that $\Pr(0<H-G(H)<1)>0$. This holds if any
supported $f$ has $0<H-|f(H)|<1$, by reflection symmetry.
Consider two deterministic complete paths assembled from the support:
one moves straight forward forever; the other moves forward for one
round and backward forever. Both have expected meeting time $J$ against
the renewal law if it is globally optimal. To justify this assertion,
use their first $k$ rounds and then return to the renewal strategy;
Proposition~\ref{prop:history-tests} gives mean $J$ for every such history
against the renewal law. If $b$ consecutive rounds have $2bH\ge1$, then
an opposing straight path in the appropriate direction in all these
rounds guarantees contact against a fixed straight mover. Likewise,
when both use the renewal law, $b$ consecutive rounds of opposite
straight choices guarantee contact from any offset. Each event has a
fixed positive probability, so these continuations have uniformly
bounded expected remaining time. Thus the difference between the
truncated-history mean and the corresponding infinite straight-path
mean tends to zero as $k\to\infty$.

During the first round the relative displacement $s-G(s)$ is
nondecreasing. Conditional on the first-round choices, the surviving
initial offsets translate to $(0,1-H+G(H))$ if $H-G(H)<1$, and there
are none otherwise. The unnormalized density of the remaining offset
$x\in(0,1)$ is therefore $h(x)=\Pr(H-G(H)<1-x)$, up to null sets.
It is nonincreasing and nonconstant under the hypothesis. The opponent's
future signed paths are fresh and independent of this offset. Let
$C(x)$ be the expected remaining meeting time if the first player
continues forward. The relative displacement is nondecreasing with
speed at most two, so for $0<x<y<1$, $C(y)-C(x)\ge(y-x)/2$.
Reflection symmetry gives $C(1-x)$ for the backward continuation.
Their mean difference (backward minus forward) is
\[
 \int_0^{1/2}(h(x)-h(1-x))(C(1-x)-C(x))\,dx>0,
\]
contradicting equality of their means. This proves the restriction.
If $H<1$, every supported path must have $|f(H)|=H$ and hence be
straight, giving mean at least $3/4$ by
Theorem~\ref{thm:single-trajectory}. The eight-word strategy excludes
this possibility.
\end{proof}

\bibliographystyle{plainnat}
{\small\setlength{\bibsep}{2pt}
\bibliography{references/references}}
\end{document}